\documentclass[11pt]{amsart}

\allowdisplaybreaks

\numberwithin{equation}{section}

\usepackage{amsmath,amsthm, amscd, amssymb, amsfonts, mathrsfs,pb-diagram,pb-xy}
\usepackage{amsxtra, color,mathtools}
\usepackage{enumitem}
\usepackage[all]{xy}
\usepackage{amssymb}
\usepackage{setspace}
\usepackage{hyperref}
\usepackage{mathabx}
\usepackage[T2A,T1]{fontenc}
\usepackage{tikz}
\usetikzlibrary{patterns}
\usetikzlibrary{arrows}
\usetikzlibrary{shapes.misc, positioning}
\usetikzlibrary{backgrounds}
\usetikzlibrary{shapes.multipart}
\usetikzlibrary{decorations.pathmorphing}
\usetikzlibrary{positioning}
\usepackage{algorithm}
\usepackage{algpseudocode}
\usepackage{chngcntr}
\usepackage{multirow}

\counterwithin*{equation}{section}

\theoremstyle{plain}
\newtheorem{theorem}{Theorem}[section]
\newtheorem{lemma}[theorem]{Lemma}
\newtheorem{proposition}[theorem]{Proposition}

\theoremstyle{definition}
\newtheorem{definition}[theorem]{Definition}
\newtheorem{example}[theorem]{Example}

\newtheorem{remark}[theorem]{Remark}

\newcommand{\com}[1]{\texttt{#1}}  
\newcommand{\fix}[1]{#1}  
\renewcommand{\lg}{\langle}
\newcommand{\rg}{\rangle}

\newcommand{\D}{\mathfrak{D}}
\newcommand{\Dd}{\mathcal{D}}
\newcommand{\Do}{\mathrm{D}}
\renewcommand{\d}{\mathfrak{d}}

\newcommand{\ydh}{{}^{H}_{H}\mathcal{YD}}
\newcommand{\yddh}{{}^{D(H)}_{D(H)}\mathcal{YD}}

\newcommand{\ydg}{{}^{G}_{G}\mathcal{YD}}

\newcommand{\rev}{\operatorname{rev}}

\newcommand{\I}{\mathbb{I}}
\newcommand{\N}{\mathbb{N}}
\newcommand{\Z}{\mathbb Z}

\newcommand\F{\mathbb{F}}
\newcommand{\Alt}{\mathbb{A}}
\newcommand{\gap}{\texttt{GAP}}

\renewcommand\L{\mathsf{L}}
\newcommand\M{\mathsf{M}}
\newcommand\V{\mathsf{V}}
\newcommand\Ss{\mathsf{S}}

\newcommand{\soc}{\operatorname{soc}}
\newcommand{\Aff}{\operatorname{Aff}}
\newcommand{\Ind}{\operatorname{Ind}}

\newcommand{\st}{\operatorname{st}}

\newcommand{\car}{\operatorname{char}}
\newcommand{\scar}{\operatorname{schar}}
\newcommand{\vcar}{\operatorname{vchar}}
\newcommand{\Aut}{\operatorname{Aut}}
\newcommand{\Autbr}{\operatorname{Aut}_{\mathrm{br}}}

\renewcommand{\H}{\operatorname{H}}
\newcommand{\Rep}{\operatorname{Rep}}
\newcommand{\Hom}{\operatorname{Hom}}

\newcommand{\ot}{\otimes}
\newcommand{\B}{\mathfrak{B}}
\newcommand{\p}{\texttt{p}}
\newcommand{\eps}{\varepsilon}
\renewcommand{\P}{\texttt{P}}
\newcommand{\ku}{\Bbbk}

\newcommand{\cG}{\mathcal{G}}

\newcommand{\cJ}{\mathcal{J}} 
\newcommand{\cQ}{\mathcal{Q}}

\newcommand{\id}{\operatorname{id}}
 
\newcommand{\opp}{\operatorname{op}} 
\newcommand{\op}{\operatorname{op}} 
  
\newcommand{\ord}{\operatorname{ord}} 
\newcommand{\diag}{\operatorname{diag}}

\newcommand{\End}{\operatorname{End}} 
 
\newcommand{\Irr}{\operatorname{Irr}} 

\renewcommand{\top}{\operatorname{top}}

\begin{document}

\title[The tetrahedron small quantum group]{On the structure of simple and Verma modules for the tetrahedron small quantum group}
\author[Ferreira, Garc\'ia Iglesias]{Juan David Ferreira, Agust\'in Garc\'ia Iglesias}

\address{FaMAF-CIEM (CONICET), Universidad Nacional de C\'ordoba,
	Medina Allen\-de s/n, Ciudad Universitaria, 5000 C\' ordoba, Rep\'ublica Argentina.}

\email{david.ferreira@mi.unc.edu.ar}
\email{agustingarcia@unc.edu.ar} 

\thanks{The work was partially supported by CONICET,
	FONCyT-ANPCyT, Secyt (UNC)}

\keywords{Hopf algebras, Nichols algebras, Representations.\\
	MSC2020: 16T05, 17B37.}

\begin{abstract}
	We study the irreducible representations of the small quantum group attached to the tetrahedron rack, namely the Drinfeld double of the bosonization of the $72$-dimensional Nichols algebra $\B(\Aff(4,\omega),-1)$ over $G=\mathbb F_4\rtimes C_6$. We compute the dimensions, Hilbert series and graded characters of its $56$ simple modules and show that all the Hilbert series are palindromic. We express the characters of the Verma modules as $\mathbb Z_{\ge0}[q^{-1}]$-combinations of shifted irreducible characters, which yields the blocks of the representation category. Finally, we show that the permutation of the weights sending the top weight of each simple module to its bottom weight is induced by a braided autoequivalence of the category of $\Do(\ku G)$-modules. Along the way we survey the algebraic framework, propose a systematic approach to these computations, and provide \textsf{GAP} algorithms that can be applied to other examples.
\end{abstract}

\maketitle

\section{Introduction}

Let $\mathfrak g$ be a finite-dimensional complex simple Lie algebra and fix a root of
unity $q$. Small quantum groups $u_q(\mathfrak g)$, introduced by Lusztig \cite{Lusztig},
are central objects in the theory of finite-dimensional Hopf algebras. Their
representations are organized by highest weights, and the torus is abelian: weights are
one-dimensional and their tensor products follow a group law. 

This paper is part of a
programme, initiated in \cite{Vay2016FK3}, that studies how this picture extends to
non-abelian tori. The bridge is Hopf algebraic:
if $\mathfrak b=\mathfrak h\oplus\mathfrak n$ is a Borel
subalgebra of $\mathfrak g$, then $u_q(\mathfrak g)$ is a quotient, by
central group-likes, of the Drinfeld double of
$u_q(\mathfrak b)\simeq u_q(\mathfrak n)\#\ku\Gamma$, the bosonization of a Nichols
algebra of diagonal type over a finite abelian group $\Gamma$, which plays the role of
the torus \cite{Lusztig}. Replacing $\Gamma$ by a finite non-abelian group $G$, and
$u_q(\mathfrak n)$ by a finite-dimensional Nichols algebra $\B(V)$, $V\in\ydg$, one
obtains the \emph{quantum groups at non-abelian groups}
\[
\D=\Do\big(\B(V)\#\ku G\big)
\]
of \cite{Vay2016FK3}, also regarded as small quantum groups with non-abelian torus
\cite{dihedral}.

Much of highest weight theory of $u_q(\mathfrak g)$ survives in this setting. 
The algebra $\D$ has a triangular decomposition $\D\simeq\B(V)\otimes\Dd\otimes\B(\overline V)$, in
which the semisimple Hopf algebra $\Dd=\Do(\ku G)$ plays the role of the Cartan
subalgebra; its simple modules are the \emph{weights}. Every simple
$\D$-module is the head $\L(\lambda)$ of a unique Verma module
$\V(\lambda)$; hence
simple $\D$-modules are in bijection with weights \cite{Vay2016FK3}, see also
\cite{BT,Vay2019Triangular}.  What
changes is the arithmetic of weights: they are no longer one-dimensional, and their
tensor products are governed by the fusion rules of $\Rep\Dd$ rather than by a group law.

The central problem is thus to
compute the characters of the simple modules, that is, their decomposition
into weights. This has been carried out in a handful of examples only: the
doubles of the Taft algebras \cite{Chen}, of the Nichols algebra of type
$\mathfrak{ufo}(7)$ \cite{ufo}, of the Fomin--Kirillov algebra
$\mathcal{FK}_3$ over $\mathbb S_3$ \cite{Vay2016FK3}, and of the Nichols algebras
over the dihedral groups $\mathbb D_{4t}$ \cite{dihedral}; see also \cite{SCZ} for
recent progress beyond simple modules.

Drawing on these examples, Vay raised the following questions
\cite[Questions 5.4--5.6]{Vay2019Triangular}.
\begin{enumerate}
	\item[(Q1)] 
	Describe the graded characters of the simple $\D$-modules.
	\item[(Q2)] 
	Are the Hilbert series of the simple $\D$-modules palindromic?
	\item[(Q3)]
	Sending the highest weight of each simple module to its lowest
	weight defines a permutation of the set of weights. Is it induced by a
	braided autoequivalence of $\Rep\Dd$?
\end{enumerate}
For $\mathcal{FK}_3$ the answer to (Q3) is positive: the permutation is
realized by the unique non-trivial braided autoequivalence of
$\Rep \Do(\ku\mathbb S_3)$, cf.\ \cite[\S5.1]{Vay2019Triangular}.
The analogue of (Q2) for restricted rational Cherednik algebras, posed by
Thiel, admits counterexamples \cite{thiel}.

In this paper we address these questions for the \emph{tetrahedron small
	quantum group}. The tetrahedron rack is the affine rack $\Aff(4,\omega)$ on
the field $\mathbb F_4=\{0,1,\omega,\omega^2\}$, with
$a\triangleright b=\omega b+\omega^2a$.
Together with the constant cocycle $-1$ it yields a
Nichols algebra $\B=\B(\Aff(4,\omega),-1)$ of dimension $72$ and top degree
$9$ \cite{grania}. In the list of affine racks with finite-dimensional Nichols
algebras \cite{garciavay,grania}, it is the next one after $\Aff(3,2)$, whose Nichols
algebra is precisely $\mathcal{FK}_3$. We realize it over
$G=\mathbb F_4\rtimes C_6\simeq\mathbb A_4\times C_2$ and consider
\[
\D=\Do\big(\B(\Aff(4,\omega),-1)\#\ku G\big).
\]
The leap from $\mathcal{FK}_3$ is substantial: $\dim\D=(72\cdot24)^2$ is
close to three million, against $(12\cdot6)^2=5184$, and there are $56$
weights instead of $8$. Our main results are the following; see
\S\ref{sec:DHmods} for the explicit formulas.

\begin{theorem}\label{thm:main}
	Let $\Lambda$ be the set of weights of $\D$.
	\begin{enumerate}[leftmargin=*]
		\item We compute the dimension and the Hilbert series of every simple
		$\D$-module $\L(\lambda)$, $\lambda\in\Lambda$. All these Hilbert series are
		palindromic. 
		\item We compute the graded character $\car(\lambda)$ of every $\L(\lambda)$, and write the
		character of every Verma module as
		$\operatorname{char}\V(\mu)=\sum_{\lambda\in\Lambda}
		t_{\mu,\lambda}(q)\operatorname{char}(\lambda)$, where
		$t_{\mu,\lambda}\in\mathbb Z[q^{-1}]$ records the graded
		multiplicity of $\L(\lambda)$ as a composition factor of
		$\V(\mu)$. 
		\item Conversely, we write each $\operatorname{char}(\lambda)$ as a
		combination of Verma characters with coefficients in
		$\mathbb Z[q^{-1}]\big[(1-q^{-6})^{-1}\big]$.
		\item The category $\Rep\D$ has $23$ blocks: one with $12$ simple modules,
		containing the trivial one; two with $6$; twelve with $2$; and eight
		singletons, given by the simple Verma modules.
		\item The top-to-bottom permutation $\p\colon\Lambda\to\Lambda$ is
		induced by a braided autoequivalence of	$\Rep\Dd$.
	\end{enumerate}
\end{theorem}

In particular, (Q1) is settled and (Q2), (Q3) have positive answers for the
tetrahedron small quantum group.

Beyond these results, we aim to make this kind of computation routine. We
review the general framework and translate it to Nichols algebras of racks,
obtaining an explicit presentation of $\D$ by generators and relations. 

We
then reduce everything to linear algebra: each Verma module becomes an
explicit matrix representation of $\D$; the simple modules arise as the
socles $\Ss(\lambda)\subseteq\V(\lambda)$, generated by $x_{\mathrm{top}}\otimes\lambda$; and
characters, composition multiplicities, blocks and the compatibility of $\p$
with the fusion rules all follow from solving linear systems.

We implement
these steps in a series of \gap{} \cite{gap} algorithms (see \S\ref{sec:gap-files}) which, once a Gr\"obner
basis of the Nichols algebra is at hand, run in a few minutes at most. 
We use the package GBNP \cite{gbnp} for the computation of the Gr\"obner basis.
Also, once $G$ and $\Lambda$ are fixed, nothing in them is specific to the tetrahedron rack, so they can be used to
explore other examples, much as Thiel's CHAMP \cite{thiel} does for restricted
rational Cherednik algebras.

\subsection{Organization}
We settle some preliminaries on Hopf algebras and Drinfeld doubles in
\S\ref{sec:preliminaries}. Next we review the literature on the
representation theory of the Drinfeld double $\D$ of a bosonized Hopf algebra
$\B(V)\#\ku G$ in \S\ref{sec:double}. Our intention is to keep the paper
self-contained and to translate these constructions to the setting in which
$V\in\ydg$ is a realization of a braided vector space determined by a rack $X$
and a cocycle $\chi$ on $X$. This is precisely the case we develop in
\S\ref{sec:DHmods}, for $X=\Aff(4,\omega)$ and $\chi\equiv-1$. In
\S\ref{sec:approach} we describe our approach to this family of examples and
develop the algorithms we implement in \texttt{GAP}.

As for our computations, we first fix the group $G$ in \S\ref{sec:DGmods}
and determine the irreducible representations of its double $\Dd=\Do(\ku G)$,
together with their fusion rules. In \S\ref{sec:DHmods} we implement our
algorithms to gather information on the irreducible $\D$-modules, such as
their characters and Hilbert series; we also compute the blocks of the
category $\Rep\D$ and show that the top-to-bottom permutation comes from a
braided autoequivalence of $\Rep\Dd$.

\subsection{GAP files}\label{sec:gap-files}
All the GAP files used for our computations are stored in 
\texttt{\url{https://github.com/juniors90/QGNAG/}},
together with the corresponding documentation.
The most relevant ones are
\begin{itemize}[leftmargin=*]
	\item \texttt{affinedouble.gi}: computes the Gr\"obner basis for the Nichols algebra $\B(\Aff(4,\omega),-1)$. 
	\item \texttt{fusion.gi}: computes the fusion rules of the simple $\Dd$-modules $\lambda\in\Lambda$.
	\item \texttt{socle.gi}: defines the Verma module $\V(\lambda)$ and computes the socle $\Ss(\lambda)\subset \V(\lambda)$. 
	It also calculates $\dim \Ss(\lambda)$, determines the characters $\car\Ss(\lambda)$ and defines the top-to-bottom permutation $\p\colon\Lambda\to\Lambda$. It also computes its Hilbert series $\tilde{\H}(\lambda)$ and checks whether it is palindromic.
	\item \texttt{quantumpols.gi}: expresses the Verma characters $\car\V(\mu)$ in terms of the irreducible characters $\car\L(\lambda)$, $\lambda,\mu\in\Lambda$. It also inverts this relation expressing $\car\L(\lambda)$ as a combination of the $\car\V(\mu)$.
	\item \texttt{braided.gi}: checks if $\p$ is compatible with the fusion rules in $\Rep\Dd$.
	\item \texttt{blocks.gi}: defines an equivalence relation between the weights and splits the category $\Rep\D$ into blocks.
\end{itemize}

\section{Preliminaries}\label{sec:preliminaries}

We work over an algebraically closed field of characteristic zero $\ku$. We set $\I_n=\{1,\dots,n\}\subset \N$ and $\I_n^\circ=\I_n\cup\{0\}$, $n\in\N$.	
We write $C_n$ for the cyclic group of order $n$ and $\mathbb{S}_n$ for the symmetric group on $n$ letters. We denote by $E_{ij}$ the $n\times n$ matrix whose only nonzero entry is a
1 in position $(i,j)\in\I_n^2$. For $\sigma\in\mathbb{S}_n$, $\Pi_\sigma$ is a $n\times n$ matrix associated to $\sigma$, namely with nonzero entries given by a 1 in positions $(\sigma(j),j)\in\I_n^2$.

\subsection{The Drinfeld double}\label{sec:doubleH}

Let $H$ be a finite-dimensional Hopf algebra with antipode $S$. The Drinfeld double $\Do(H)$ is a Hopf algebra with underlying coalgebra structure given by that of $H\ot H^*$ and multiplication
\[
(h\# f)(h'\# f')=f_{(1)}(h'_{(1)})f_{(3)}(S(h'_{(3)}))hh'_{(2)}\# f'f_{(2)}, \ h,h'\in H, f,f'\in H^*.
\]
We write $h\#f=h\ot f$, or simply $hf$, for an element of $\Do(H)$.
We identify $H=H\# \eps$ and $H^{*\op}=1\# H^{*\op}$ as Hopf subalgebras of $\Do(H)$.

When $G$ is a finite group, the Drinfeld double $\Dd=\Do(\ku G)$ of $\ku G$, also denoted $\Do(G)$, is the vector space $\ku G\ot \ku^G$ with multiplication
\begin{align}\label{rel:DG}
	\delta_hg=g\delta_{g^{-1}hg},
\end{align} 
where we write $\delta_h\in\ku^G$ for the map $\delta_h(g)=\delta_{g,h}$, $g\in G$. 

\subsubsection{Irreducible $\Dd$-modules}\label{sec:irred-Dd-mod}

Recall that the category $\Rep \Dd$ is semisimple. 
To characterize and classify the simple modules, choose an element $g$ for each conjugacy class $\mathcal{O}_g$ of $G$; this determines a
subset $\mathcal{Q}$ of $G$. Let $G_g = \{x \in G|xg = gx\}$
be the centralizer subgroup of $g$ in $G$.

The simple $\mathcal{D}$-modules are parametrized by pairs $(g,\varrho)$, for $g\in\cQ$ and $\varrho : G_g \to \End(U)$ an
irreducible representation of $G_g$. Explicitly, for each $(g,\varrho)$, these are the $\ku G$-modules
\[
M (g, \varrho) := \Ind^G_{G_g} U = \Bbbk G \otimes_{\Bbbk G_g} U
\]
with the $\ku^G$-module structure given by
\[
\delta_h\cdot\, x\ot u= \delta_h(xgx^{-1}) x\ot u.
\]

\subsection{Nichols algebras and braided vector spaces}
A \emph{braided vector space} is a pair $(V,c)$, where $V$ is a vector space and
$c\in\operatorname{GL}(V\ot V)$ satisfies the braid equation
\[
(c\ot\id)(\id\ot c)(c\ot\id)=(\id\ot c)(c\ot\id)(\id\ot c).
\]
Hence, for $n\ge2$, there is a representation
$\rho_n\colon\mathbb B_n\to\operatorname{GL}(V^{\ot n})$ given by
$\rho_n(\sigma_i)=c_i\coloneq\id^{\ot(i-1)}\ot c\ot\id^{\ot(n-i-1)}$, where
$\sigma_1,\dots,\sigma_{n-1}$ are the standard generators of $\mathbb B_n$.
Let $s_i=(i\ i{+}1)\in\mathbb S_n$. Let $M\colon\mathbb S_n\to\mathbb B_n$ be the Matsumoto
section of the projection $\mathbb B_n\to\mathbb S_n$, $\sigma_i\mapsto s_i$.
Set $\cJ_0=\cJ_1=0$ and 
\[
\varsigma_n=\sum_{\sigma\in\mathbb S_n}\rho_n(M(\sigma))\in\End(V^{\ot n}),\qquad
\cJ_n(V,c)=\ker\varsigma_n\quad(n\ge2).
\]
The \emph{Nichols algebra} of
$(V,c)$ is the graded algebra $\B(V,c)=T(V)/\cJ(V,c)$, for $\cJ(V,c)=\oplus_{n\ge0}\cJ_n(V,c)$, see
\cite[Proposition 3.2.12]{AG1}. 

\subsubsection{YD-modules and realizations}
Let $H$ be a finite-dimensional Hopf algebra with antipode $S$. 
We denote by $\ydh$ the
braided monoidal category of left Yetter--Drinfeld modules over $H$. 

A \emph{realization} of
a braided vector space $(V,c)$ over $H$ is a structure of object of $\ydh$ on $V$ such that
$c$ coincides with the categorical braiding $c_{V,V}$. 
In this case $\B(V)=\B(V,c)$ is a graded braided Hopf algebra in $\ydh$, with
$V$ primitive, namely $\Delta(v)=v\ot 1+1\ot v$.

A realization of $(V,c)$ over $H$ extends to a realization over $\Do(H)$: we keep the
coaction, now with values in $H\subset \Do(H)$, and let $H^*$ act by
\[
f\cdot v=f(v_{(-1)})\,v_{(0)},\qquad f\in H^*,\ v\in V.
\]
Since the coaction is unchanged, so is the braiding. Hence $\B(V)$ is also a braided Hopf
algebra in $\yddh$; we form the bosonization $\B(V)\#\Do(H)$. This is the Hopf algebra 
$\B(V)\ot \Do(H)$ with
\[
(b\#\xi)(b'\#\xi')=b\,(\xi_{(1)}\cdot b')\#\xi_{(2)}\xi',\qquad
\Delta(v)=v\ot1+v_{(-1)}\ot v_{(0)},
\]
for $b,b'\in\B(V)$, $\xi,\xi'\in \Do(H)$ and $v\in V$. In particular,
$hv=(h_{(1)}\cdot v)\,h_{(2)}$ and $fv=f_{(1)}(v_{(-1)})\,v_{(0)}f_{(2)}$.

\subsubsection{The braided vector space $\overline V$}\label{sec:dualbvs}
Let $\overline V=V^*$, with the following structure of Yetter--Drinfeld module over
$H^{*\opp}$ \cite[Lemma 5]{Vay2016FK3}, \cite[Lemma 4.3]{Vay2019Triangular}. For $f\in H^*$, $y\in\overline V$,
$v\in V$ and $h\in H$,
\[
(f\cdot y)(v)=f\big(S^{-1}(v_{(-1)})\big)\,y(v_{(0)}),\qquad
y_{(-1)}(h)\,y_{(0)}(v)=y(h\cdot v),
\]
so that $y_{(-1)}\ot y_{(0)}\in H^{*\opp}\ot\overline V$. As for $V$, this extends to a
realization over $\Do(H)$: we keep the coaction, with values in $H^{*\opp}\subset \Do(H)$,
and let $H$ act by
\[
h\cdot y=y_{(-1)}\big(S(h)\big)\,y_{(0)},\qquad\text{that is,}\qquad
(h\cdot y)(v)=y\big(S(h)\cdot v\big).
\]
Hence $\overline V$ and the dual object $V^*$ of $V$ in $\ydh$ coincide as
$\Do(H)$-modules, but not as Yetter--Drinfeld modules: the coaction
$y\mapsto y_{[-1]}\ot y_{[0]}$ of $V^*$ takes values in $H$, with
$y_{[-1]}\,y_{[0]}(v)=S^{-1}(v_{(-1)})\,y(v_{(0)})$.
Writing $(y\ot y')(v\ot w)=y(v)\,y'(w)$, the corresponding braidings are
\begin{align*}
	c_{\overline V,\overline V}(y\ot y')(v\ot w)
	&=y'(v_{(0)})\,y\big(S^{-1}(v_{(-1)})\cdot w\big),\\
	c_{V^*,V^*}(y\ot y')(v\ot w)
	&=y(w_{(0)})\,y'(w_{(-1)}\cdot v).
\end{align*}
Now a direct computation gives $c_{\overline V,\overline V}=c_{V^*,V^*}^{-1}$. Since
$\cJ(W,c_{W,W})=\cJ(W,c_{W,W}^{-1})$ for every $W\in\ydh$ \cite[Lemma 1.11]{AHS},
we get 
\[
\cJ(\overline V)=\cJ(V^*);
\] hence $\B(\overline V)=\B(V^*)$ as algebras, while
their coproducts differ.

\subsection{The Drinfeld double of $\B(V)\#H$}\label{sec:DH}
Fix $H$ a finite-dimensional Hopf algebra and $V\in\ydh$ with $\dim\B(V)<\infty$.

Let us fix  $A=\B(V)\#H$ and $\D=\Do(A)$, with the conventions in \S\ref{sec:doubleH}.

We regard $V$ and $H$ inside $A$. We regard $H^*$ inside $A^*$ via the transpose of the
projection $A\to H$, $b\#h\mapsto\varepsilon(b)h$, and $\overline V\subset A^*$ via
$y(b\#h)=y(\pi_V(b))\,\varepsilon(h)$, where $\pi_V(b)\in V$ stands for the component of degree 1 of $b$.

The subalgebras of $\D$ generated by $V,H,H^*$ and by $\overline V,H,H^*$ are Hopf
subalgebras isomorphic to
\[
\D^{\le0}\coloneq\B(V)\#\Do(H)\qquad\text{and}\qquad\D^{\ge0}\coloneq\B(\overline V)\#\Do(H),
\]
respectively; their intersection is $\D^0\coloneq \Do(H)$; see \cite[Lemma 7]{Vay2016FK3}, \cite[Lemma 4.3]{Vay2019Triangular}. 
Moreover, $\D$ is generated as an algebra by $\D^{\le0}$ and $\D^{\ge0}$ subject only to the
cross relations
\[
yv-(y_{(-1)}\cdot v)\,y_{(0)}=y(v)-y_{(0)}(v_{(0)})\,y_{(-1)}v_{(-1)},
\qquad y\in\overline V,\ v\in V.
\]
Explicitly, these read
\[
yv=v_{(0)}\big(S^{-1}(v_{(-1)})\cdot y\big)+y(v)-\varphi_{y,v_{(0)}}\,v_{(-1)},
\]
where $\varphi_{y,w}\in H^*$ is given by $\varphi_{y,w}(h)=y(h\cdot w)$, $h\in H$.

\section{Review: On $\D$-modules}\label{sec:double}

Fix a finite group $G$ and set $H=\ku G$, $\Dd=\Do(H)$. 
Let $\Lambda=\{\lambda_1,\dots,\lambda_\theta\}$ be a list of the irreducible $\Dd$-modules, up to isomorphism, see \S\ref{sec:irred-Dd-mod}.

\subsection{Verma modules}
\label{sec:Computing_Verma_modules}

Let $\B=\B(V)$ be a Nichols algebra in $\ydg$; set $A=\B(V)\# \ku G$ and fix a basis $\{x_1,\dots, x_n\}$ of the braided vector space $V$.
Let $n_{\top}$ be the {\it top degree} in $\B$ and fix $x_{\top}\in\B^{n_{\top}}$ a homogeneous element. Thus $\B=\bigoplus_{k=0}^{n_{\top}}\B^k$ with $\B^0=\ku$ and $\B^{n_{\top}}=\ku\{x_{\top}\}$.

Consider the Drinfeld double $\D=\Do(A)$. As vector spaces:
\[
\D\simeq \B(V)\otimes \Dd\otimes \B(\bar{V})
\]
Let $\{y_i:i\in\I_n\}\subset \bar{V}$ be the dual basis  of  $\{x_i:i\in\I_n\}$; set $\bar\B=\B(\bar{V})$.

We induce a grading in $\D=\oplus_{k\in\Z} \D_k$ by declaring $\Dd\subset \D_0$ and setting 
\begin{align*}
	\deg(x_i)=-1, \qquad \deg(y_i)=1, 
\end{align*}
for each $i\in\I_n$. We thus set $\D^{\geq 0}\coloneq\bar{\B}\#\Dd$. 
The Verma module $\V(\lambda)$ associated to the weight $\lambda\in\Lambda$ is constructed by letting the $y_i$, $i\in\I_n$ act by zero on $\lambda$, so $\lambda$ becomes a $\D^{\geq 0}$-module and setting
\[
\V(\lambda)=\D\ot_{\D^{\geq 0}} \lambda.
\] 
In particular, $\V(\lambda)\simeq \B\ot \lambda$ is a (negatively) graded $\D$-module:
\[
\V(\lambda)=\bigoplus_{k=-n_{\top}}^0 \V_k(\lambda), \qquad \V_k(\lambda)=\B^{-k}\ot \lambda, \ k\leq 0.
\]

\subsection{Irreducible modules}
The irreducible $\D$-modules can be obtained in two equivalent ways:
\begin{itemize}
	\item as the quotient $\L(\lambda)=\V(\lambda)/\M(\lambda)$ of $\V(\lambda)$, where $\M(\lambda)$ is the maximal proper submodule of $\V(\lambda)$, so $\L(\lambda)=\lg \overline{1\ot \lambda}\rg$;
	\item or as the socle $\Ss(\lambda)$ of $\V(\lambda)$. Here $\Ss(\lambda)=\lg x_{\top}\ot \lambda\rg\subset \V(\lambda)$.
\end{itemize}
We refer to \cite[Theorem 4]{Vay2016FK3}, also \cite[Corollary 3.6]{dihedral} for details.
As such, they inherit from $\V(\lambda)$ a (negative) grading. As $\L(\lambda)$ is generated in degree 0, it has a {\it bottom degree} $-b_\lambda\geq -n_{\top}$; while $\Ss(\lambda)$ has a {\it top degree} $-d_\lambda\leq 0$, since it is generated in degree $-n_{\top}$. Namely
\[
\L(\lambda)=\bigoplus_{k=-b_\lambda}^0 \L_k(\lambda), \qquad \Ss(\lambda)=\bigoplus_{k=-n_{\top}}^{-d_\lambda} \Ss_k(\lambda).
\]

We consider their corresponding Hilbert polynomials in $\Z [t^{-1}]$:
\begin{align*}
	\H(\lambda)&=\sum_{k=-b_\lambda}^0 \dim\L_k(\lambda)t^k, & \tilde{\H}(\lambda)&=\sum_{k=-n_{\top}}^{-d_\lambda} \dim \Ss_k(\lambda)t^k.	
\end{align*}
It is an open question whether these polynomials are always palindromic, that is whether $\dim\L_{k}(\lambda)=\dim\L_{-b_\lambda-k}(\lambda)$ for $-b_\lambda/2\leq k\leq 0$; see \cite[Question 5.5]{Vay2019Triangular}.

\subsection{Character formulas}

If $M = \bigoplus_{j=0}^K M_{-j}$ is a $\mathbb{Z}_{\leq 0}$-graded $\D$-module, we can calculate its decomposition as a graded sum of $\Dd$-simple modules:
$$M = \bigoplus_{j=0}^{K} \bigoplus_{i=1}^\theta \lambda_i[-j]^{k_{ij}}$$
where $\lambda_i[-j]$ denotes the simple $\Dd$-module $\lambda_i\in\Lambda$ concentrated in degree $-j\leq 0$. 
Equivalently, $M_{-j} \cong \bigoplus_{i=1}^\theta \lambda_i^{k_{ij}}$ as a $\Dd$-module and
\begin{align}\label{eqn:dimHom}
	k_{ij}=\dim\Hom_\Dd(\lambda_i,M_{-j}).
\end{align}
We write $M[d]$ for the shifted graded module with $M[d]_k=M_{k-d}$, $d\in\Z$.
\begin{definition}
	The character $\car M$ is defined as 
	\begin{align}\label{eqn:carM}
		\car M = \sum_{j=0}^K \sum_{i=1}^\theta k_{ij} \, {\lambda_i}q^{-j}.
	\end{align}
\end{definition}
We fix the following notation:
\begin{align*}
	\car(\lambda)&\coloneq \car \L(\lambda), & \scar(\lambda)&\coloneq \car \Ss(\lambda), & \vcar(\lambda)&\coloneq \car \V(\lambda).
\end{align*}

\subsubsection{Characters of Verma Modules}\label{sec:char-verma}
Let $\B\cong \bigoplus_{j=0}^{n_{\top}} \bigoplus_{i=1}^{\theta} \lambda_i[-j]^{b_{ij}}$ be the decomposition of the Nichols algebra $\B$ as a negatively graded $\Dd$-module.
We shall denote by $\beta_{\top}\in\Lambda$ the (1-dimensional) weight of $\B^{n_{\top}}$.

Also, let the fusion rules for $\Dd$-modules be: 
\begin{equation}\label{eqn:fusion}
	\lambda_i\ot \lambda_j=\bigoplus_{k=1}^\theta \lambda_k^{N^{ij}_k}.
\end{equation}

The Verma module of highest weight $\lambda_\ell$ is such that $\V(\lambda_\ell) \cong \B \otimes \lambda_\ell$ as $\Dd$-modules.
Hence  
$\car \V(\lambda_\ell) = \sum_{i,k=1}^{\theta}\sum_{j=0}^{n_{\top}} N_k^{i\ell} b_{ij} \, q^{-j} {\lambda_k}$. Namely
\begin{equation}\label{eqn:vcar}
	\vcar (\lambda_\ell) =  \sum_{j,k} m_{kj}^\ell \, q^{-j} {\lambda_k},  \text{ for } m_{kj}^\ell = \sum_{i} N_k^{i\ell} b_{ij}
\end{equation}
is an alternative to \eqref{eqn:dimHom}.

\subsection{Character relations}
We can express the Verma characters as a linear combination of the irreducible characters over $\mathbb{Z}[q^{-1}]$:
\begin{equation}\label{eqn:obj}
	\vcar (\lambda_\ell) = \sum_{p=1}^\theta t_{\ell,p}(q) \car (\lambda_p)
\end{equation}
where $t_{\ell,p}(q) \neq 0$ if and only if some shift $\L(\lambda_p)[-d]$ appears as a composition factor $M_r/M_{r-1}$ in the graded composition series of $\V(\lambda_\ell)$:
$$0 = M_0 \subset M_1 \subset \dots \subset M_n = \V(\lambda_\ell).$$
The  coefficients $t_{\ell,p}(q)$ are unique, because the highest term of $q^{-d}\car(\lambda_p)$ is $\lambda_pq^{-d}$.
Also, if we write the polynomials explicitly as:
\begin{equation*}
	t_{\ell,p}(q) = \sum_{d} f_d^{\ell,p}  q^{-d}
\end{equation*}
then each coefficient $f_d^{\ell,p} \in \mathbb{Z}_{\geq 0}$ counts the exact number of consecutive quotients $M_r/M_{r-1}$ in the composition series that are isomorphic to $\L(\lambda_p)[-d]$.

\subsection{Blocks}
To calculate the total multiplicity of the simple $\L(\lambda_p)$ inside $\V(\lambda_\ell)$ as an ordinary $\Dd$-module (forgetting the grading), we evaluate the polynomial at $q=1$:
\[
[\V(\lambda_\ell) : \L(\lambda_p)] = t_{\ell,p}(1) = \sum_d f_d^{\ell,p}.
\]
Notice that Verma modules are indecomposable (they have simple head). Let 
$\mathsf{P}(\lambda)$ denote the projective cover of $\L(\lambda)$.
By \cite{VayQuantum}, Brauer/BGG reciprocity $[\mathsf{P}(\lambda):\V(\mu)]=[\V(\mu):\L(\lambda)]$ holds. 
As a result,  we can use the information above to compute the {\it blocks} of the category:
this is the decomposition of $\Lambda$ in terms of the equivalence relation generated by
\begin{equation}\label{eqn:block-relation}
	\lambda_i\sim \lambda_j \ \text{ if } \ t_{i,j}(1)\text{ or }t_{j,i}(1)\neq 0.
\end{equation}
We refer to \cite{BT,VayQuantum} for more detail.

\begin{remark}\label{rem_KL}
	Note that $t_{\ell,p}\in\delta_{\ell p}+q^{-1}\mathbb Z[q^{-1}]$, so the matrix is invertible over $\mathbb Z[[q^{-1}]]$. Hence we can invert identity \eqref{eqn:obj} to express the characters of the irreducible modules $\car(\lambda)$ as a combination of the characters $\vcar(\lambda)$.
\end{remark}

\subsection{From the socle to the head}
By definition $\L_0(\lambda)=\ku\{\overline{1\ot \lambda}\}\simeq \lambda$ as $\D$-modules. Observe that the bottom component $\L_{-b_{\lambda}} (\lambda)$ is a single weight $\texttt{p}(\lambda)\in\Lambda$, as the $x_i$, $i\in\I_n$, kill it, so any so any proper nonzero $\Dd$-submodule would generate a proper nonzero $\D$-submodule. 
This defines a permutation
\begin{align}\label{eqn:p}
	\p\colon \Lambda\to \Lambda
\end{align}
on the set of weights $\Lambda$ \cite[Corollary 2.4]{Vay2019Triangular}. 

We refer to this as a {\it top-to-bottom} permutation, as it assigns to the {\it top} weight $\lambda$ of $\L(\lambda)$ (sitting in degree zero), the {\it bottom} weight $\texttt{p}(\lambda)$ sitting in degree $-b_\lambda$. 
When considering the socle $\Ss(\lambda)$, the situation differs, as $\lambda$ may neither be the top nor the bottom weight. Indeed, the bottom weight of $\Ss(\lambda)$, sitting in degree $-n_{\top}$ is 
$\lambda^\vee\coloneq \beta_{\top}\ot \lambda$.

We have the following well-known isomorphism, cf. \cite[Theorem 5]{Vay2016FK3}. We add a proof for context and notation. 
Let us fix:
\begin{equation}\label{eqn:tau}
	\tau\colon\Lambda\to\Lambda, \quad \lambda\mapsto \beta_{\top}^*\ot \p(\lambda).
\end{equation}
If $\beta_{\top}$ is self-dual, then $\tau(\lambda)=\p(\lambda)^\vee$.
\begin{lemma}\label{lem:socle-quotient}
	Let $\lambda\in \Lambda$, then
	\begin{equation}\label{eqn:L=S}
		\L(\lambda)\cong  \Ss(\tau(\lambda))[d_{\tau(\lambda)}].
	\end{equation}
	In particular, we derive the following identifications:
	\begin{align}\label{eqn:translation}
		\H(\lambda)&=t^{d_{\tau(\lambda)}}\tilde{\H}(\tau(\lambda)), & \car(\lambda)&=q^{d_{\tau(\lambda)}}\scar({\tau(\lambda)}).
	\end{align}	
\end{lemma}
\begin{proof}
	Let $M \coloneq \Ss(\lambda)[d_\lambda]$: this is an irreducible $\D$-module with top degree zero and whose  bottom degree has weight $\lambda^\vee$, hence $M\simeq \L(\p^{-1}(\lambda^\vee))$. Thus \eqref{eqn:L=S} holds and the last identities follow consequently.
\end{proof}

\subsection{A braided equivalence} It is an open question, see \cite{Vay2019Triangular}, whether the permutation $\p:\Lambda\to \Lambda$ in \eqref{eqn:p} is the shadow of a braided autoequivalence of $\Rep \Dd$. A necessary, though not sufficient, condition can be stated as follows. 
We write $\p(i)$ for $p(\lambda_i)$, $\lambda_i\in\Lambda$, $i\in\I_{\theta}$.
\begin{lemma}\label{lem:p-fusion-compat}
	Let $(N^{ij}_k)_{i,j,k}$ characterize the fusion rules in $\Rep \Dd$ as in \eqref{eqn:fusion}.
	If $\p\colon\Lambda\to\Lambda$ is induced by a braided equivalence $\P\colon \Rep \Dd\to \Rep \Dd$, then
	\[
	N_k^{\,\p(i),\p(j)}
	=
	N_{\p^{-1}(k)}^{\,i,j}
	\qquad
	\forall\, i,j,k.
	\]
\end{lemma}
\begin{proof}
	Compare $\P(\lambda_i\ot\lambda_j)\simeq \bigoplus\limits_{k=1}^\theta \lambda_{\p(k)}^{N^{ij}_k}$ and $\P(\lambda_i)\ot \P(\lambda_j)\simeq \bigoplus\limits_{k=1}^\theta \lambda_k^{N^{\p(i)\p(j)}_k}$.
\end{proof}

\subsection{Small quantum groups associated to racks}
A source of examples of braided vector spaces is given by racks and cocycles.
A \emph{rack} is a non-empty set $X$ with an operation $\rhd\colon X\times X\to X$ such
that $i\rhd\underline{\ \ }$ is bijective and $i\rhd(j\rhd k)=(i\rhd j)\rhd(i\rhd k)$ for
all $i,j,k\in X$. For instance, a union of conjugacy classes in a group is a rack with
$i\rhd j=iji^{-1}$. A \emph{$2$-cocycle} on $X$ is a map $\chi\colon X\times X\to\ku^\times$
such that
\[
\chi(i,j\rhd k)\,\chi(j,k)=\chi(i\rhd j,i\rhd k)\,\chi(i,k),\qquad i,j,k\in X;
\]
for instance, any constant map. Then $\chi^{-1}\colon(i,j)\mapsto\chi(i,j)^{-1}$ is also a
$2$-cocycle, and $V=\ku X=\ku\{x_i:i\in X\}$ is a braided vector space with
\[
c^\chi(x_i\ot x_j)=\chi(i,j)\,x_{i\rhd j}\ot x_i,\qquad i,j\in X.
\]
We write $\B(X,\chi)=T(V)/\cJ(X,\chi)$ for its Nichols algebra and $\cG(X,\chi)$ for a
chosen set of homogeneous generators of $\cJ(X,\chi)$.

The \emph{dual rack} is $X^*=(X,\rhd^{-1})$, where $i\rhd^{-1}j=k$ if and only if
$i\rhd k=j$, and $\chi^*(i,j)\coloneq\chi(i,i\rhd^{-1}j)$ is a $2$-cocycle on $X^*$.

\begin{lemma}\label{le:dual-rack}
	Let $\rev\colon T(V)\to T(V)^{\op}$ be the algebra map determined by $\rev(x_i)=x_i$,
	$i\in X$. Then
	\[
	\cJ(X^*,\chi^*)=\rev\cJ(X,\chi^{-1}).
	\]
\end{lemma}
\begin{proof}
	Let $\tau\colon V\ot V\to V\ot V$ be the flip. Then $(c^{\chi^*})^{-1}=\tau c^{\chi^{-1}}\tau$,
	as both map $x_k\ot x_i$ to $\chi(i,k)^{-1}x_i\ot x_{i\rhd k}$. It is easy to check that
	$\cJ\big(V,\tau c^{\chi^{-1}}\tau\big)=\rev\cJ(X,\chi^{-1})$. Since
	$\cJ(X^*,\chi^*)=\cJ\big(V,(c^{\chi^*})^{-1}\big)$ by \cite[Lemma 1.11]{AHS}, the lemma
	follows.
\end{proof}

Let $G$ be a finite group. A \emph{principal YD-realization} of $(X,\chi)$ over $G$
\cite[Definition 3.2]{AG2} is a triple $(\cdot,g,(\chi_i)_{i\in X})$, where $\cdot$ is an action of $G$ on
$X$, and $g\colon X\to G$, $i\mapsto g_i$, and $\chi_i\colon G\to\ku^\times$ are maps
such that
\begin{align}
	\begin{split}\label{eqn:realization}
		g_{h\cdot i}&=hg_ih^{-1} \text{ and } g_i\cdot j=i\rhd j,\\
		\chi_i(ht)&=\chi_{t\cdot i}(h)\,\chi_i(t)  \text{ and }  \chi_i(g_j)=\chi(j,i),
	\end{split}
\end{align}
for all $h,t\in G$ and $i,j\in X$. Then $(\ku X,c^\chi)$ is realized over $\ku G$ by setting $h\cdot x_i=\chi_i(h)\,x_{h\cdot i}$ and
$x_i\mapsto g_i\ot x_i$. This can be extended to $\Dd\coloneq \Do(G)$ by
$\delta_h\cdot x_i=\delta_{h,g_i}\,x_i$. 
Hence $\B(X,\chi)\#\Dd$ is generated by $\Dd$
and $x_i$, $i\in X$, subject to the relations of $\Dd$, $\cG(X,\chi)$ and
\begin{align}\label{rel:XG}
	hx_i&=\chi_i(h)\,x_{h\cdot i}\,h, & x_i\,\delta_h&=\delta_{g_ih}\,x_i,
\end{align}
with $\Delta(x_i)=x_i\ot1+g_i\ot x_i$, for $h\in G$, $i\in X$.

Let $\{y_i\}_{i\in X}\subset \overline V=V^*$ be the dual basis to $\{x_i\}_{i\in X}$. Then $\Dd$ acts on $\overline V$ by
\[
\delta_h\cdot y_i=\delta_{h,g_i^{-1}}\,y_i,\qquad h\cdot y_i=\chi_i(h)^{-1}\,y_{h\cdot i},
\]
and the coaction of $\overline V$ takes values in $\ku^G\subset\Dd$, by
\S\ref{sec:dualbvs}. On the other hand, the
dual object $V^*$ of $V$ in $\ydg$ is the principal YD-realization
$(\cdot,g^{-1},(\chi_i^{-1})_{i\in X})$ of $(X^*,\chi^*)$. Hence $y_i\mapsto x_i$ induces
an algebra isomorphism $\B(\overline V)=\B(V^*)\simeq\B(X^*,\chi^*)$. By
Lemma~\ref{le:dual-rack}, the defining relations of $\B(\overline V)$ are
$\rev\cG(X,\chi^{-1})$, written in the $y_i$. 

Thus $\B(\overline V)\#\Dd$ is generated
by $\Dd$ and $y_i$, $i\in X$, subject to the relations of $\Dd$, these relations and, for $h\in G$, $i\in X$:
\begin{align}\label{rel:YG}
	hy_i&=\chi_i(h)^{-1}\,y_{h\cdot i}\,h, & y_i\,\delta_h&=\delta_{g_i^{-1}h}\,y_i,
\end{align}

Now we can translate the general description of the Drinfeld double in \S\ref{sec:DH} to the language of racks.

\begin{proposition}\label{pr:double-racks}
	Let $(\cdot,g,(\chi_i)_{i\in X})$ be a principal YD-realization of $(X,\chi)$ over a finite
	group $G$, with $\dim\B(X,\chi)<\infty$, and let $\D=\Do(\B(X,\chi)\#\ku G)$. Then $\D$ is
	generated by $\Dd=\Do(G)$ and $\{x_i,y_i:i\in X\}$, subject to the relations of $\Dd$ and:
	\begin{itemize}
		\item the smash relations \eqref{rel:XG} and \eqref{rel:YG};
		\item the Nichols relations: $\cG(X,\chi)$ in the $x_i$, and $\rev\cG(X,\chi^{-1})$ in
		the $y_i$;
		\item the cross relations
		\begin{equation}\label{rel:yx}
			y_ix_j-\chi(j,j\rhd^{-1}i)\,x_j\,y_{j\rhd^{-1}i}=\delta_{i,j}-\mathfrak m_{i,j}\,g_j,
			\qquad i,j\in X,
		\end{equation}
		where $\mathfrak m_{i,j}\coloneq\,\sum\limits_{\mathclap{h\in G: h\cdot j=i}}\chi_j(h)\,\delta_h\in\ku^G$.
	\end{itemize}
\end{proposition}

\begin{proof}
	Apply \S\ref{sec:DH} with $H=\ku G$, using the explicit form of the cross relations with
	$y=y_i$ and $v=x_j$. Since $v_{(-1)}\ot v_{(0)}=g_j\ot x_j$, we have
	\[
	x_j\big(g_j^{-1}\cdot y_i\big)=\chi_i(g_j^{-1})^{-1}\,x_j\,y_{g_j^{-1}\cdot i}
	=\chi(j,j\rhd^{-1}i)\,x_j\,y_{j\rhd^{-1}i},
	\]
	where the last equality uses $\chi_i(g_j^{-1})^{-1}=\chi_{g_j^{-1}\cdot i}(g_j)$, which
	follows from the cocycle condition on $(\chi_i)_{i\in X}$. Moreover, $y_i(x_j)=\delta_{i,j}$
	and $\varphi_{y_i,x_j}=\mathfrak m_{i,j}$.
\end{proof}

\begin{remark}
	The elements $\mathfrak m_{i,j}$ also describe the coaction of $\overline V$, namely
	$y_i\mapsto\sum_{j\in X}\mathfrak m_{i,j}\ot y_j$. Hence
	$\Delta(y_i)=y_i\ot1+\sum_{j\in X}\mathfrak m_{i,j}\ot y_j$ in $\D$.
\end{remark}
\subsubsection{Affine racks}
Affine racks are given by pairs $(A,T)$ where $A$ is an abelian group and $T\in\Aut(A)$ is an automorphism. The rack action is
\[
a\rhd b=T(b)+(\id-T)(a).
\]
A family of examples is constructed via the underlying abelian structure $A_q$ on a finite field $\mathbb{F}_q$ with $T$ given by multiplication by a nonzero element $\varsigma\in\mathbb{F}_q$. We denote these racks by $\Aff(q,\varsigma)$. It follows that $\Aff(q,\varsigma)^*=\Aff(q,\varsigma^{-1})$.

Let us fix a constant cocycle $\chi(a,b)\equiv \xi\in\ku^\times$, $a,b\in A$. 
The corresponding braided vector space can be realized as a Yetter-Drinfeld module over $\ku G$ for
\begin{equation}\label{eqn:realizationG}
	G=A\rtimes_T C_\ell,
\end{equation}
with $\ell=\mathrm{lcm}(\ord(T),\ord(\xi))$ and action $\gamma a\gamma ^{-1}=T(a)=\varsigma a$, for $a\in A$ and $\gamma$ a fixed generator of $C_\ell$. The realization is achieved via
\begin{align*}
	a&\mapsto g_a\coloneq (a, \gamma), & \chi_a(b,\gamma^n)&=\xi^n,
\end{align*}
with $G$-action given by $h\cdot a=b$ if $hg_ah^{-1}=g_b$, for all $a,b\in A, n\in\N, h\in G$. 

The Nichols algebras $\B(\Aff(q,\varsigma),\xi)$ of finite dimension known so far are associated to the pairs:
\begin{align*}
	(3,2), && (4,\omega), &&  (5,2), && (5,3), && (7,3), && (7,5).
\end{align*}
Here $\omega\in\mathbb{F}_4$ is an element of order three and $\xi=-1$.
We refer to \cite{garciavay} for details, see also \cite[Theorem 2.12]{carnovale} and references therein.
If we allow non-constant cocycles, then one more example appears, with underlying rack $\Aff(4,\omega)$ \cite[Proposition 36]{vendraminF4}. 

\begin{example}
	Let us focus on the rack $\Aff(4,\omega)$. Its underlying set is $\{0,1,\omega,\omega^2\}$ with action
	$a\rhd b=\omega b+\omega^2a$, that is:
	\begin{table}[htbp]
		\centering
		\begin{tabular}{c|cccc}
			$\rhd$ & 0 & 1 & $\omega$ & $\omega^2$  \\
			\hline
			0          & 0            & $\omega$ & $\omega^2$            & 1 \\
			1          & $\omega^2$            & 1 & 0            & $\omega$ \\
			$\omega$          & 1            & $\omega^2$ & $\omega$            & 0 \\
			$\omega^2$         & $\omega$            & 0 & 1            & $\omega^2$
		\end{tabular}
	\end{table}
	
	The Nichols algebra $\B(\Aff(4,\omega),-1)$ was computed in \cite{grania} and it has dimension $72$. It is generated by elements $x_0,x_1,x_\omega,x_{\omega^2}$ and determined by quadratic relations
	\begin{align}\label{rels:nichols_quadratic}
		x_i^2, && x_ix_j+x_{\omega^2i+\omega j}x_i+x_jx_{\omega^2i+\omega j}
	\end{align}
	for $i\neq j\in\mathbb{F}_4$, plus an extra relation of degree 6:
	\begin{align}\label{rels:nichols_extra}
		(x_\omega x_1x_0)^2+(x_1x_0x_\omega)^2+(x_0x_\omega x_1)^2.
	\end{align}
	A basis is obtained by multiplying one element in each set below from left to right in all the possible ways:
	\begin{align*}
		&\{1, x_0\}, &
		&\{1, x_1, x_1x_0\}, &
		&\{1, x_{\omega}x_1x_0\}, &
		&\{1, x_{\omega}, x_{\omega}x_1\}, &
		&\{1, x_{\omega^2}\}.
	\end{align*}
	Its top element is thus
	\[
	x_{\top}=x_0 x_1x_0x_{\omega}x_1x_0 x_{\omega}x_1x_{\omega^2}.
	\]
	In particular, the Hilbert series of $\B(\Aff(4,\omega),-1)$ is given by
	\begin{multline}\label{eqn:hilbertnichols}
		\H_\B=t^{-9}+4 t^{-8}+8t^{-7} + 11 t^{-6} + 12 t^{-5} \\
		+ 12 t^{-4} + 11 t^{-3} + 8 t^{-2} + 4 t^{-1}+ 1.
	\end{multline}
\end{example}

\section{Our approach to computations}\label{sec:approach}

In this section we write down the ideas on which our \gap\,algorithms rely.
We fix a braided vector space $V=\ku\{x_1,\dots,x_n\}$. 
We use the package \texttt{GBNP} to obtain a Gr\"obner basis for the ideal $\cJ(V)$ defining the Nichols algebra $\B(V)$. 
We thus turn the Verma modules $\V(\lambda)=\B(V)\ot \lambda$ into a matrix representation of $\D$, see \S\ref{algo:verma}. 

Then we use \texttt{SubAlgebraModule} to consider the submodule generated by $x_{\top}\ot \lambda\in \V(\lambda)$: this coincides with $\Ss(\lambda)\coloneq \soc\V(\lambda)$, which is irreducible. 

We start by computing the (shifted) characters
\[
q^{d_\lambda}\scar(\lambda)=\lambda^\vee q^{-n_{\top}+d_\lambda}+\dots+\top(\Ss(\lambda))q^0
\]
cf. \eqref{eqn:translation}. We proceed as in \S\ref{algo:chars}.
This already determines the permutation $\p\colon\Lambda\to \Lambda$ from \eqref{eqn:p}; hence also $\tau$ as in \eqref{eqn:tau}. 
We recover the characters 
\[
\car(\lambda)=\p(\lambda) q^{-b_{\lambda}}+\dots+\lambda\,q^0
\] 
as $\car(\lambda)=q^{d_\tau(\lambda)}\scar(\tau(\lambda))$, by Lemma \ref{lem:socle-quotient}. 
We determine the  Hilbert series by computing the dimension of each homogeneous summand.

\subsection{Matrix representation of Verma modules}\label{algo:verma}

Fix $\lambda\in\Lambda$. By definition, $\V(\lambda)$ is isomorphic to the vector space $\mathfrak{B}(V)\ot \lambda$. 
We let $\{b_1,\dots,b_N\}$ and $\{v_1,\dots,v_m \}$
denote linear bases of $\mathfrak{B}(V)$ and $\lambda$ and fix the ordered basis 
\[
\{b_i\ot v_j:i\in\I_N,j\in\I_m\}=\{b_1\ot v_1,b_2\ot v_1,\dots,b_N\ot v_1, \dots, b_N\ot v_m\}
\]
of $\V(\lambda)$. We write $g(i)\in G$ for the $G$-degree of $b_i$ in $\ydg$, $i\in\I_N$.

Then $\V(\lambda)$ is uniquely determined by the action of the generators $\{x_i,y_j:i,j\in\I_n\} \cup \{g,\delta_g: g\in G\}$ of $\mathfrak{D}$. 
Moreover, we can restrict the subset $\{g:g\in G\}$ to a subset $\Gamma\subset G$ of generators of $G$.

Next, we write down the matrices 	$[x_i]_\lambda$, $[g]_\lambda$, $[\delta_g]_\lambda$, $[y_i]_\lambda$
associated to these generators on our basis.

\subsubsection{} If $X_i$ denotes the $N\times N$ matrix of $x_i\in V$ via the regular representation of $\B(V)$, namely that of multiplication of $x_i$, then 
\[
[x_i]_\lambda=\diag(\underbrace{X_i,\dots,X_i}_{m\text{ times}}).
\]
\subsubsection{} 
Let $M_g$ be the matrix of the action of $g\in G$ on the basis $\{b_1,\dots,b_N\}$.
Also, let $L_g^\lambda=(\upsilon^{\lambda,g}_{p,q})_{p.q\in\I_m}$ be the matrix associated to the action of $g$ on the underlying $\mathcal{D}$-module $\lambda$. Then 
\[
[g]_\lambda=L_g^\lambda\ot M_g.
\]

\subsubsection{} Recall that $\delta_hb_i=b_i\delta_{g(i)^{-1}h}$ in $\mathfrak{D}$. As well, the action of $\delta_h$ on the underlying $\mathcal{D}$-module $\lambda$ is diagonal,  with $\delta_h\cdot v_i=\epsilon^\lambda_{h,i}v_i$, for $\epsilon^\lambda_{h,i}\in\{0,1\}$. These two facts give $\delta_h\cdot b_iv_j=\epsilon^\lambda_{g(i)^{-1}h,j}b_iv_j$, or
\[
[\delta_h]_\lambda=\diag(\epsilon^\lambda_{g(1)^{-1}h,1},\dots,\epsilon^\lambda_{g(N)^{-1}h,1},\dots, \epsilon^\lambda_{g(N)^{-1}h,m}).
\]
\subsubsection{} 
Now, let the product $y_ib_j$ in $\mathfrak{D}$ be represented as
\[
y_ib_j=\sum_{r\in\I_N}\sum_{g,h\in G}\mu^{i,j}_{r,g,h}b_rg\delta_h+\sum_{k\in\I_n}\sum_{r\in\I_N}\sum_{g,h\in G}\bar{\mu}^{i,j}_{r,g,h}b_rg\delta_hy_k.
\]
As the second sum acts by zero on $\lambda$, this leads to 
\begin{align*}
	y_i\cdot b_j\ot v_{\ell}&=\sum_{r\in\I_N}\sum_{g,h\in G}\mu^{i,j}_{r,g,h}b_r\ot g\delta_h\cdot v_\ell=\sum_{r\in\I_N}\sum_{g,h\in G}\epsilon^\lambda_{h,\ell}\mu^{i,j}_{r,g,h}b_r\ot g\cdot v_\ell\\
	&=\sum_{r\in\I_N}\sum_{g,h\in G}\sum_{s\in\I_m}\epsilon^\lambda_{h,\ell}\upsilon^{\lambda,g}_{s,\ell}\mu^{i,j}_{r,g,h}b_r\ot v_s.
\end{align*}
Hence, if $a=N(s-1)+r$ and $b=N(\ell-1)+j$, then 
\[
([y_i]_\lambda)_{a,b}=\sum_{g,h\in G}\epsilon^\lambda_{h,\ell}\upsilon^{\lambda,g}_{s,\ell}\mu^{i,j}_{r,g,h}.
\]

\subsection{Computation of characters}\label{algo:chars}

Let $M = \bigoplus_{j=0}^K M_{-j}$ be a $\mathbb{Z}_{\leq 0}$-graded $\D$-module. The coefficients $k_{ij}$ in $\car M$ as in \eqref{eqn:carM} can be computed as 
\[
k_{ij}=\dim \Hom_{\Dd}(\lambda_i,M_{-j})
\]

Our algorithm runs as follows. Let $d_i=\dim \lambda_i$, $m_j=\dim M_{-j}$. Then the non-negative integer $m_{ij}$ is the number of free variables in the linear system
on $d_im_j$ variables $\Phi\in\ku^{m_j\times d_i}$
\begin{align*}
	\Phi[h]_{i}-[h]_{-j}\Phi = 0.
\end{align*}
where $h$ runs over a fixed set of generators of $\Dd$ and $[h]_i$ is the matrix representing the action of $h$ in the simple $\Dd$-module $\lambda_i$ and $[h]_{-j}$ is the matrix associated to the action of $h$ on the homogeneous component $M_{-j}$ of $M$; in particular the matrix describing the action of $h$ on $M$ is the block matrix $[h]_M=\diag([h]_{-K},\dots,[h]_0)$.

We apply this idea to the submodule $M=\Ss(\lambda)\subset \V(\lambda)$. Observe, nonetheless, that when $M=\V(\lambda)$, this gives an alternative to \S\ref{sec:char-verma}.

\begin{remark}\label{rem:algo:fusion}
	This idea can be used to compute the fusion rules of simple modules of the semisimple algebra $\Dd$ as in \eqref{eqn:fusion} via
	\[
	N^{ij}_k=\dim_{\ku}
	\Hom_{\Dd}
	(\lambda_k,\lambda_i\ot \lambda_j).
	\]
\end{remark}

\subsection{Character relations}\label{algo:KLpols}

To compute Equation \eqref{eqn:obj}, we use the following vector-space decomposition procedure, for each weight $\lambda_p\in\Lambda$:
\begin{enumerate}[leftmargin=*]
	\item Represent each irreducible character $\car (\lambda_p) = \sum_{i,j} c_{ij}^p \, {\lambda_i}q^{-j} $ as a vector in $\mathbb{Q}^{(n_{\top}+1)\theta}$:
	\[
	\nu_{p} = (c_{1,n_{\top}}^p, \dots, c_{\theta,n_{\top}}^p, \; \dots, \; c_{1,0}^p, \dots, c_{\theta,0}^p) \in \mathbb{Q}^{(n_{\top}+1)\theta}.
	\]
	Note that $c_{i,\ell}^p = 0$ for all $i$ whenever $\ell > b_p\coloneq\operatorname{bot}(\L(\lambda_p))$ (minimal nonzero degree in $\L(\lambda_p)$). Also, $c_{r,0}^p=\delta_{p,r}$ and $c_{r,b_p}^p=\delta_{\texttt{p}(p),r}$.
	
	\item For each shift $0 \le d \le n_{\top}^p=n_{\top}-b_p$, the character $\car (\lambda_p)[-d] = q^{-d} \car (\lambda_p)$ corresponds to {\it left-shifting} the first $d\theta$ components:
	\[
	q^{-d}\cdot\nu_p = (c_{1,n_{\top}-d}^p, \dots, c_{\theta,n_{\top}-d  }^p, \; \dots, \; c_{1, 0}^p, \dots, c_{\theta, 0}^p,\underbrace{0, \dots, 0}_{d\theta \text{ zeros}}) \in \mathbb{Q}^{(n_{\top}+1)\theta}.
	\]
	
	\item Form the linearly independent collection of allowable shifted characters:
	\[
	\mathfrak{b} = \{ q^{-d}\cdot\nu_p \mid 1 \le p \le \theta, \; 0 \le d \le n_{\top}^p \}.
	\]
	
	\item Represent the Verma module character $\vcar (\lambda_\ell) = \sum_{j,k} m_{kj}^\ell \, {\lambda_k}q^{-j}$ as:
	\[
	\epsilon_\ell = (m_{1,n_{\top}}^\ell, \dots, m_{\theta,n_{\top}}^\ell, \; \dots, \; m_{1,0}^\ell, \dots, m_{\theta,0}^\ell) \in \mathbb{Q}^{(n_{\top}+1)\theta}.
	\]
	Observe that $m_{p,0}^\ell=\delta_{p,\ell}$ and $m_{p,n_{\top}}^\ell=\delta_{p,\ell^\vee}$, for $\lambda_{\ell^\vee}\coloneq \lambda_\ell^\vee=\beta_{\top}\ot \lambda_\ell$.
	\item Solve the linear system to express $\epsilon_\ell$ in the basis $\mathfrak{b}$ of this subspace:
	\[
	\epsilon_\ell = \sum_{p=1}^\theta \sum_{d=0}^{n_{\top}^p} f_d^{\ell,p} \, q^{-d}\cdot\nu_p.
	\]
\end{enumerate}
We implement this in \com{quantumpols.gi}.

\subsection{Blocks}\label{algo:blocks}

We construct in \com{blocks.gi} the equivalence relation \eqref{eqn:block-relation} to classify the blocks of $\Rep\D$ as follows.
For each $p\in\I_{\theta}$, let us set 
\[
R_{p}=\{r: t_{p,r}(1)+t_{r,p}(1)\neq 0\}.
\]
Observe $p\in R_{p}$, for all $p$.
\begin{enumerate}
	\item We fix $p=1$ and consider the set $B_{1,1}=R_1$.
	\item Next, we consider $B_{1,k+1}=\,\bigcup\limits_{\mathclap{r\in B_{1,k}}}R_r$, $k\geq 1$.
	\item We set $B_1=B_{1,k}$, for the first $k$ such that $B_{1,k+1}=B_{1,k}$.
\end{enumerate}
This is our first block. The $\ell$th block, $\ell>1$, is constructed by iterating this procedure, starting with $p=\min\{p\in\I_{\theta}:p\notin B_k,k<\ell\}$.

\subsection{The basis of Verma characters}\label{algo:KLseries}

Additionally, we can invert the relations found in \S\ref{algo:KLpols} to obtain the characters $\car(\lambda)$ in terms of $\vcar(\mu)$, $\lambda,\mu\in\Lambda$. We use the block decomposition from \S\ref{algo:blocks} to deal with linear systems of smaller size.

\section{Weights and fusion rules}\label{sec:DGmods}
Let $\mathbb{F}_4 = \{0, 1, \omega, \omega^2\}$ denote the finite field of four elements, considered as an elementary abelian 2-group $(C_2 \times C_2, +)$, and let $C_6 = \langle \gamma \mid \gamma^6 = 1 \rangle$. We consider the group $G$ given by the semidirect product 
\begin{equation}\label{eqn:group}
	G = \mathbb{F}_4 \rtimes_\omega C_6,
\end{equation}
where $C_6$ acts on $\mathbb{F}_4$ by multiplication by $\omega$.
In this section we classify the irreducible representations of the Drinfeld double $\Dd=\Do(\ku G)$ and compute their fusion rules. 

Our strategy is as follows: to present the modules, we fix in \S\ref{sec:presentation} a presentation of $G$ to write down the matrices associated to the generators; we shall also pinpoint the idempotents in $\ku^G$ which lead to nonzero projections.

To find the $\Dd$-modules, we split in \S\ref{sec:direct} our group $G$ into a direct product $G_1\times G_2$ of subgroups and classify the irreducible modules for the Drinfeld doubles $\Dd_1=\Do(\ku G_1)$ and $\Dd_2=\Do(\ku G_2)$. We present in \S\ref{sec:simpleG} the $\Dd$-modules as Deligne tensor products $M_1\boxtimes M_2$, for each pair of irreducible modules $(M_1,M_2)\in \Rep\Dd_1\times \Rep\Dd_2$.
This approach, seemingly indirect, will be the key for our conclusion in \S\ref{sec:braided} about braided autoequivalences in $\Rep \Dd$.

\subsection{Two presentations}
We establish two presentations of our group $G$: by generators and relations and as a direct product of subgroups.
We write $(a,s)$ to refer to an element $(a,\gamma^s)\in G$; $a\in\F_4$, $s\in\I_5^\circ$.

\subsubsection{Generators and relations}\label{sec:presentation}
The group $G$ is generated by 
\begin{align*}
	t&=(0,1), & y&=(\omega,0), & z&=(1,0),
\end{align*}
with $x \coloneq t^2 = (0,2)$ acting as a 3-cycle on $\mathbb{F}_4 \setminus \{0\} = \{z, y, yz\}$. Thus:
\begin{equation}\label{eqn:relsG}
	G=\lg t, y, z |\, t^6=y^2=z^2=1, \quad ty=yzt,\quad tz=yt,\quad yz=zy\rg.
\end{equation}
As $y=tzt^{-1}$, we describe the $\Dd$-modules in terms of matrices $[t]$ and $[z]$.

\subsubsection{A direct product}\label{sec:direct}
The normal subgroup 
\[V_4 \coloneq \{(0,0), (1,0), (\omega,0), (\omega^2,0)\} \cong C_2 \times C_2\] together with $x$ generates a subgroup $G_1$ isomorphic to the alternating group $\Alt_4 \cong V_4 \rtimes C_3$. Moreover, the element $c \coloneq t^3 = (0,3)$ is a non-trivial central element of order $2$ in $G$. Thus, $G$ admits a factorization:
\begin{equation*}
	G \cong \Alt_4 \times C_2.
\end{equation*}
Hence, if $\Dd_1=\Do(\Alt_4)$ and $\Dd_2=\Do( C_2)$, $\Dd$ factorizes as $\Dd\cong \Dd_1 \otimes \Dd_2$ and the category $\Rep \Dd$ is the Deligne tensor product $\Rep \Do(\Alt_4) \boxtimes \Rep \Do(C_2)$. 
Thus each irreducible $\Dd$-module $M$ factorizes as $M\simeq M_1\boxtimes M_2$ as above. 

\subsection{Irreducible $\mathcal{D}_i$-modules}
We classify the simple modules associated to $\Dd_1$ and $\Dd_2$, starting from the latter.

\subsubsection{$\Dd_2$-modules}\label{sec:D2}
The list $\Lambda_2$ of irreducible $\Do(C_2)$-modules is given by the four 
modules $N(i,\sigma_k)$ associated with the (singleton) conjugacy classes of 
$c^i$ for $i=0,1$, and the representations of the centralizer $C_{c^i}=\lg c\rg=C_2$ are given by $\sigma_k(c)=(-1)^k$, $k=0,1$.

\subsubsection{$\Dd_1$-modules}\label{sec:D1}
There are four conjugacy classes in $\Alt_4$, with representatives $e$, $z$, $x$ and $x^2$. The corresponding centralizers are, respectively: the whole group $\Alt_4$, the abelian subgroup $V_4 \cong C_2 \times C_2$ and the cyclic group $\langle x \rangle=\langle x^2 \rangle \cong C_3$. We write $\zeta\in\ku$ for a fixed primitive
cube root of $1$.	

For each class, the corresponding modules are:
\begin{itemize}[leftmargin=*]
	\item Class $\mathcal{C}_1 = \{e\}$: The simple $\Alt_4$-modules extend to:
	\begin{enumerate}
		\item three irreducible 1-dimensional $\Dd_1$-modules $P(e, \tau_i)$, $i=0,1,2$, with:
		\[z = 1, \qquad x = \zeta^i\]
		\item one  3-dimensional module $P(e, \tau_{\st})$ with basis $\{v_1,v_2,v_3\}$ and action
		\[
		x = \Pi_{(123)},
		\quad 
		z = \diag(1,-1,-1).
		\]
	\end{enumerate}
	The support is concentrated on $e$, so $\delta_e = \operatorname{id}$ and $\delta_u = 0$ for $u \neq e$.
	\item Class $\mathcal{C}_2 = \{y, z, yz\}$. We have four modules $P(z, \chi_{(a,b)})$, parametrized by the 
	characters $\chi_{(a,b)}\in \widehat{V_4}$, $a,b \in\{0,1\}$: 
	\[
	\chi_{(a,b)}(z)=(-1)^a, \qquad \chi_{(a,b)}(yz)=(-1)^b.
	\]
	We fix a basis by choosing coset representatives $S = \{e, x, x^2\}$ in $\Alt_4/V_4$. The action is:
	\[
	x = \Pi_{(123)}, \qquad 
	z = \diag((-1)^a,(-1)^{a+b},(-1)^{b}).
	\]
	The non-zero dual elements are
	$\delta_z = E_{11}$, $\delta_{yz} = E_{22}$, $\delta_{y} = E_{33}$.
	\item Class $\mathcal{C}_3 = \{x, xy, xz, xyz\}$. There are 3 simple modules $P(x,\zeta^k)$, $k=0,1,2$, of dimension 4. The coset representatives are $S = \{e, z, yz, y\}$, yielding the basis $\{v_e, v_z, v_{yz}, v_{y}\}$.
	The generators act by:
	\[
	x = \zeta^k\Pi_{(234)} \qquad 
	z = \Pi_{(12)(34)}.
	\]
	The non-zero projections are 
	$\delta_x = E_{11},   \delta_{xyz} = E_{22},  \delta_{xy} = E_{33},  \delta_{xz} = E_{44}$.
	\item Class $\mathcal{C}_4 = \{x^2, x^2y, x^2z, x^2yz\}$ is analogous, leading to modules $P(x^2, \zeta^k)$. In the basis 
	$\{v_e, v_z, v_{yz}, v_{y}\}$ the matrix $z$ is above and $x$ is multiplied by $\zeta^{2k}$ instead of $\zeta^k$, so $x^2$ has a factor $\zeta^k$ that identifies the module. The non-zero projections are $\delta_{x^2}=E_{11}$, $\delta_{x^2y}=E_{22}$, $\delta_{x^2z}=E_{33}$, $\delta_{x^2yz}=E_{44}$.
\end{itemize}

\subsection{Irreducible $\Dd$-modules}\label{sec:simpleG}

We now present our list of weights $\Lambda=\Lambda_1\boxtimes \Lambda_2$ given by the irreducible $\Dd$-modules. We split our classification in four sub-lists, from  \S\ref{sec:DGmods-1} to \S\ref{sec:DGmods-4} and state the result in Proposition \ref{pro:classification}.

\subsubsection{The 1-dimensional $\tau$-modules.}\label{sec:DGmods-1}

These are the  1-dimensional $\Dd$-modules given by the Deligne tensor product:
\begin{equation}\label{eqn:tau-mods}
	M(s,\tau_{i\,j}) \coloneq P(e,\tau_{-j}) \boxtimes N(s, \sigma_i), \quad i,s\in\{0,1\}, j\in\{0,1,2\}.
\end{equation}
The generators $t = x^2 \otimes c$ and $z = z \otimes e$ act on the tensor product by
\begin{align*}
	[t] &= (x^2 \cdot 1) \otimes (c \cdot 1) = (-1)^i\zeta^{j}, & [z] &= (z \cdot 1) \otimes (e \cdot 1) = 1,
\end{align*}
while the only non-zero matrix for $\ku^G$ is $\delta_{t^{3s}} = \delta_e \otimes \delta_{c^s} = 1$.

\subsubsection{The 3-dimensional $\rho$-modules.}\label{sec:DGmods-2}

We construct the $\Dd$-modules:
\begin{equation}\label{eqn:rho-mods}
	M(s,\rho_i) \coloneq P(e,\tau_{\st}) \boxtimes N(s, \sigma_i), \quad s,i\in \{0,1\}.
\end{equation}

On $\{v_1\ot 1,v_2\ot 1,v_3\ot 1\}$ the action of $t=x^2\otimes c$ and $z=z\otimes e$ yields
\begin{align*}
	[t]&=(-1)^i\Pi_{(123)}, &
	[z]&=\diag(1,-1,-1).
\end{align*}
The only non-zero matrix for $\ku^G$ is $\delta_{t^{3s}} = \delta_e \otimes \delta_{c^{s}} = \id_3$.

\subsubsection{The 3-dimensional $\chi$-modules.}\label{sec:DGmods-3}

We construct the $\Dd$-modules
\begin{equation}\label{eqn:chi-mods}
	M(s,\chi_{(i,j,k)}) \coloneq P(z, \chi_{(i,j)}) \boxtimes N(s, \sigma_k), \quad s,i,j,k\in  \{0,1\}.
\end{equation}
Fixing the basis $\{ e \otimes  1 , x\otimes 1, x^2\otimes 1 \}$, the action of the group generators $t = x^2 \otimes c$ and $z = z \otimes e$ gives
\begin{align*}
	[t] &=(-1)^k\Pi_{(123)},
	&
	[z] &=	\diag((-1)^i,(-1)^{i+j},(-1)^{j}).
\end{align*}
The non-zero matrices in $\ku^G$ are given by the support projections:
\begin{align*}
	\delta_{zt^{3s}} &=E_{11} , & \delta_{yzt^{3s}}&=E_{22}, & \delta_{yt^{3s}} &=E_{33}.
\end{align*}

\subsubsection{The 4-dimensional $\eta$-modules.}\label{sec:DGmods-4}
For $a\in\{1,2\}$, $k\in\{0,1,2\}$, $s,j\in\{0,1\}$ we now consider the modules 
$P(x^a,\zeta^k)\boxtimes N(s,\sigma_j)$. On the basis $\{v_e\ot 1,v_z\ot 1, v_{yz}\ot 1, v_y\ot 1\}$
the generators $t = x^2 \otimes c$ and $z = z \otimes e$ yield
\begin{align*}
	[t]&=(-1)^j\zeta^{2ak}\Pi_{(243)}&
	[z]&=\Pi_{(12)(34)}.
\end{align*}
Hence, for $0\leq \ell\leq 5$ determined by $\ell \equiv  3j+2ak \pmod{6}$,  we set:
\begin{equation}\label{eqn:eta-mods}
	M(s,\eta^a_\ell)\coloneqq P(x^a,\zeta^k)\boxtimes N(s,\sigma_j),
\end{equation}
so that $t$ acts by the permutation $(243)\in\mathbb{S}_4$ multiplied by $(-\zeta)^\ell$.
The non-zero dual matrices in $\ku^G$ are:
\begin{itemize}[leftmargin=*]
	\item When $a=1$: $\delta_{t^{3s+2}} = E_{11},   \delta_{yt^{3s+2}} = E_{22},  \delta_{zt^{3s+2}} = E_{33},  \delta_{yzt^{3s+2}} = E_{44}$.
	\item When $a=2$: $\delta_{t^{3s-2}}=E_{11}$, $\delta_{yzt^{3s-2}}=E_{22}$, $\delta_{yt^{3s-2}}=E_{33}$, $\delta_{zt^{3s-2}}=E_{44}$.
\end{itemize}

\subsubsection{Classification} We confirm that the modules introduced above are a complete list of irreducible $\Dd$-modules, up to isomorphism.

\begin{proposition}\label{pro:classification}
	Let $M$ be a irreducible $\Dd$-module. Then $M$ is isomorphic to one and only one of the modules in \eqref{eqn:tau-mods}, \eqref{eqn:rho-mods}, \eqref{eqn:chi-mods} and \eqref{eqn:eta-mods}.
\end{proposition}
\begin{proof}
	As $G\simeq\Alt_4\times\langle c\rangle$, each conjugacy class of $G$ contains exactly one
	element $uc^s$, with $u\in\{e,z,x,x^2\}$ and $s\in\{0,1\}$. Its centralizer is
	$G_{uc^s}=(\Alt_4)_u\times\langle c\rangle$, whose irreducible representations are the
	$\varrho\otimes\sigma_k$, with $\sigma_k$ as in \S\ref{sec:D2} and $\varrho$ as in  \S\ref{sec:D1}. 
	By \S\ref{sec:irred-Dd-mod}, the irreducible $\Dd$-modules are, up to isomorphism, the modules
	$M(uc^s,\varrho\otimes\sigma_k)\simeq P(u,\varrho)\boxtimes N(s,\sigma_k)$. 
	
	These are: $M(s,\tau_{ij})=M(c^s,\tau_{-j}\otimes\sigma_i)$ and
	$M(s,\rho_i)=M(c^s,\tau_{\st}\otimes\sigma_i)$ for $u=e$;
	$M(s,\chi_{(i,j,k)})=M(zc^s,\chi_{(i,j)}\otimes\sigma_k)$ for $u=z$; and
	$M(s,\eta^a_\ell)=M(x^ac^s,\zeta^k\otimes\sigma_j)$ for $u=x^a$. In the last case,
	$(k,j)\mapsto\ell\equiv3j+2ak\pmod 6$ is bijective, with inverse $j\equiv\ell\pmod 2$,
	$k\equiv2a\ell\pmod 3$.
\end{proof}

\subsection{Fusion rules}

In this part we compute the fusion rules for the tensor product of two simple $\Dd$-modules $M,M'$.
Recall that $M\ot M'\cong M'\ot M$, so we compute only one product for each pair.
Next, $s,s'\in\{0,1\}$ and
$h,h'\in\{1,2\}$. The first argument of $M$ is read modulo $2$, the index
$\ell$ of $\eta$ modulo $6$, the indices of $\tau_{ij}$ modulo $2$ and $3$,
respectively, and the indices of $\rho$ and $\chi$ modulo $2$.

\begin{proposition}\label{pro:fusion}
	The fusion rules of $\Dd$-modules are as follows. 
	\begin{enumerate}
		\item Fix $M=M(s,\tau_{ij})$. Then
		\begin{align*}
			&M\otimes M(s',\rho_k)\simeq M(s+s',\rho_{i+k}), \,
			M\otimes M(s',\chi_{(a,b,c)})\simeq M(s+s',\chi_{(a,b,i+c)}),\\
			&M\otimes M(s',\tau_{kl})\simeq M(s+s',\tau_{i+k,\,j+l}), \,
			M\otimes M(s',\eta^h_\ell)\simeq M(s+s',\eta^h_{\ell+3i+4j}).
		\end{align*}
		\item Fix $M=M(s,\rho_i)$. Then
		\begin{enumerate}
			\item $M\otimes M(s',\rho_k)\simeq\bigoplus\limits_{r=0}^{2}M(s+s',\tau_{i+k,\,r})\oplus 2\,M(s+s',\rho_{i+k})$,
			\item $M\otimes M(s',\chi_{(a,b,c)})\simeq\,\bigoplus\limits_{\mathclap{(u,v)\neq(a,b)}}M(s+s',\chi_{(u,v,c+i)})$,
			\item $M\otimes M(s',\eta^h_\ell)\simeq\,\bigoplus\limits_{\mathclap{\ell'\equiv\ell+i\ (2)}}M(s+s',\eta^h_{\ell'})$.
		\end{enumerate}
		\item Fix $M=M(s,\chi_{(i,j,k)})$. 
		\begin{enumerate}
			\item If $M'=M(s',\chi_{(a,b,c)})$, with $(a,b)=(i,j)$, then
			\[M\ot M'\simeq \bigoplus\limits_{r=0}^{2}M(s+s',\tau_{k+c,\,r})\oplus 2\,M(s+s',\chi_{(a,b,k+c)}). \]
			\item If $M'=M(s',\chi_{(a,b,c)})$, with $(a,b)\neq (i,j)$, then
			\[M\ot M'\simeq M(s+s',\rho_{k+c})\oplus\, \bigoplus\limits_{\mathclap{(u,v)\notin\{(i,j),(a,b)\}}}M(s+s',\chi_{(u,v,k+c)}). \]
			\item $M\otimes M(s',\eta^h_\ell)\simeq\,\bigoplus\limits_{\mathclap{\ell'\equiv\ell+k\ (2)}}M(s+s',\eta^h_{\ell'})$.
		\end{enumerate}	
		\item Fix $M=M(s,\eta^h_\ell)$ and $M'=M(s',\eta^{h'}_{\ell'})$, and set
		$m\equiv\ell+\ell'\pmod 6$.
		\begin{enumerate}
			\item If $h=h'$, then
			\[
			M\otimes M'\simeq M(s+s',\eta^{3-h}_m)^{\oplus2}\oplus M(s+s',\eta^{3-h}_{m+2})\oplus M(s+s',\eta^{3-h}_{m+4}).
			\]
			\item If $h\neq h'$, then for $i\equiv m\pmod 2$ and $j\equiv m\pmod 3$:
			\[
			M\otimes M'\simeq M(s+s',\tau_{ij})\oplus M(s+s',\rho_i)\oplus\bigoplus_{a,b}M(s+s',\chi_{(a,b,i)}).
			\]
			\end {enumerate}
		\end{enumerate}
	\end{proposition}
	\begin{proof}
		We use \com{fusion.gi}, following Remark \ref{rem:algo:fusion}. 
		For each pair of weights $\lambda_i, \lambda_j\in\Lambda$, this algorithm 
		explicitly computes the number $N^{ij}_k$ in \eqref{eqn:fusion}.
		The statement in the proposition synthesizes this information. 
	\end{proof}

	\subsection{Enumeration and notation}\label{sec:enumeration}

	We fix once and for all the following enumeration of the simple $\Dd$-modules.
	When convenient, we shall denote
	\[
	\underline{k}=\text{ module $M$ in the $k$th position}.
	\]
	\begin{align*}
		1. \   & M(0,\tau_{00}) &
		2. \   & M(0,\tau_{12}) &
		3. \   & M(0,\tau_{01}) &
		4. \   & M(0,\tau_{10}) \\
		5. \   & M(0,\tau_{02}) &
		6. \   & M(0,\tau_{11}) &
		7. \   & M(1,\tau_{00}) &
		8. \   & M(1,\tau_{12}) \\
		9. \   & M(1,\tau_{01}) &
		10. \  & M(1,\tau_{10}) &
		11. \  & M(1,\tau_{02}) &
		12. \  & M(1,\tau_{11}) \\
		13. \  & M(0,\rho_{0}) &
		14. \  & M(0,\rho_{1}) &
		15. \  & M(1,\rho_{0}) &
		16. \  & M(1,\rho_{1}) \\
		17. \  & M(0,\chi_{(0,0,0)}) &
		18. \  & M(0,\chi_{(0,0,1)}) &
		19. \  & M(0,\chi_{(0,1,0)}) &
		20. \  & M(0,\chi_{(0,1,1)}) \\
		21. \  & M(0,\chi_{(1,0,0)}) &
		22. \  & M(0,\chi_{(1,0,1)}) &
		23. \  & M(0,\chi_{(1,1,0)}) &
		24. \  & M(0,\chi_{(1,1,1)}) \\
		25. \  & M(1,\chi_{(0,0,0)}) &
		26. \  & M(1,\chi_{(0,0,1)}) &
		27. \  & M(1,\chi_{(0,1,0)}) &
		28. \  & M(1,\chi_{(0,1,1)}) \\
		29. \  & M(1,\chi_{(1,0,0)}) &
		30. \  & M(1,\chi_{(1,0,1)}) &
		31. \  & M(1,\chi_{(1,1,0)}) &
		32. \  & M(1,\chi_{(1,1,1)}) \\
		33. \  & M(1,\eta^{2}_{0}) &
		34. \  & M(1,\eta^{2}_{1}) &
		35. \  & M(1,\eta^{2}_{2}) &
		36. \  & M(1,\eta^{2}_{3}) \\
		37. \  & M(1,\eta^{2}_{4}) &
		38. \  & M(1,\eta^{2}_{5}) &
		39. \  & M(0,\eta^{1}_{0}) &
		40. \  & M(0,\eta^{1}_{1}) \\
		41. \  & M(0,\eta^{1}_{2}) &
		42. \  & M(0,\eta^{1}_{3}) &
		43. \  & M(0,\eta^{1}_{4}) &
		44. \  & M(0,\eta^{1}_{5}) \\
		45. \  & M(0,\eta^{2}_{0}) &
		46. \  & M(0,\eta^{2}_{1}) &
		47. \  & M(0,\eta^{2}_{2}) &
		48. \  & M(0,\eta^{2}_{3}) \\
		49. \  & M(0,\eta^{2}_{4}) &
		50. \  & M(0,\eta^{2}_{5}) &
		51. \  & M(1,\eta^{1}_{0}) &
		52. \  & M(1,\eta^{1}_{1}) \\
		53. \  & M(1,\eta^{1}_{2}) &
		54. \  & M(1,\eta^{1}_{3}) &
		55. \  & M(1,\eta^{1}_{4}) &
		56. \  & M(1,\eta^{1}_{5}).
	\end{align*}

\section{Irreducible $\D$-modules and character formulas}\label{sec:DHmods}

In this section we apply our methods to determine a series of facts about the representation theory of
\[
\D=\Do(\B(\Aff(4,\omega),-1)\#\ku (\F_4\rtimes C_6)).
\]
If $G=\F_4\rtimes C_6$ as in \eqref{eqn:relsG}, then by Proposition \ref{pr:double-racks}, this is the algebra generated by 
$\Dd=\Do(G)$ as in \eqref{rel:DG} and $\{x_i,y_i:i\in \F_4\}$, subject to the smash relations \eqref{rel:XG} and \eqref{rel:YG}, the cross relations
\eqref{rel:yx}, the Nichols relations \eqref{rels:nichols_quadratic} and \eqref{rels:nichols_extra} in the $x_i$, and the (reversed) Nichols relations for the $y_i$:
\begin{align}\begin{split}\label{eqn:reversednichols}
		y_i^2, &\qquad  y_jy_i+y_iy_{\omega i+\omega^2 j}+y_{\omega i+\omega^2 j}y_j, \,i\neq j\\
		&( y_0y_1y_{\omega^2})^2+(y_{\omega^2}y_0y_1)^2+(y_1y_{\omega^2} y_0)^2.
	\end{split}
\end{align}

We write $\Lambda$ for the set of weights, namely the simple $\Dd$-modules.
Recall from \S\ref{sec:DGmods} that $\Lambda=\Lambda_\tau\sqcup\Lambda_\rho\sqcup\Lambda_\chi\sqcup\Lambda_\eta$, where 
\begin{enumerate}
	\item $\Lambda_\tau=\{M(s,\tau_{i\,j}): s,i\in\{0,1\}, j\in\{0,1,2\}\}$, as in \S\ref{sec:DGmods-1}.
	\item $\Lambda_\rho=\{M(s,\rho_i): s,i\in\{0,1\}\}$, as in \S\ref{sec:DGmods-2}.
	\item $\Lambda_\chi=\{M(s,\chi_{(i,j,k)}): s,i,j,k\in\{0,1\}\}$, as in \S\ref{sec:DGmods-3}.
	\item $\Lambda_\eta=\{M(s,\eta^a_\ell): s\in\{0,1\}, a\in\{1,2\}, 0\leq \ell\leq 5\}$, as in \S\ref{sec:DGmods-4}.
\end{enumerate}
Also, we recall the enumeration of $\Lambda$ from \S\ref{sec:enumeration}.

In \S\ref{sec:hilbert} we compute the dimension of every irreducible $\D$-module $\L(\lambda)$, $\lambda\in\Lambda$. We also compute its Hilbert series $\H(\lambda)$.
In \S\ref{sec:chars} we present the characters $\car(\lambda)$ for every $\L(\lambda)$.
This information allows us to define the ``top-to-bottom'' correspondence \eqref{eqn:p} in this case. We show in \S\ref{sec:braided} that this is indeed the shadow of a braided autoequivalence in $\Rep\Dd$.

In \S\ref{sec:KLpols} we express the characters $\vcar(\mu)$ of the Verma modules $\V(\mu)$, $\mu\in\Lambda$, in terms of the characters $\car(\lambda)$ computed before. These data split the category into blocks, which we describe in \S\ref{sec:blocks}. Also, we invert these expressions in \S\ref{sec:KLseries} to obtain the irreducible characters $\car(\lambda)$ in terms of the Verma characters.
To start with, we single out the subsets
\begin{align*}
	\Lambda_L&=\{\lambda\in\Lambda:\L(\lambda)\simeq \lambda\}, & \Lambda_V&=\{\lambda\in\Lambda:\L(\lambda)\simeq \V(\lambda)\}.
\end{align*}
If $\lambda\in\Lambda_L$, then $\dim \L(\lambda)=\dim \lambda$ and $\H(\lambda)=\dim \lambda$.
If $\lambda\in\Lambda_V$, then $\dim \L(\lambda)=\dim\B\dim \lambda=72\dim \lambda$ and $\H(\lambda)=\dim\lambda\cdot \H_\B$, see \eqref{eqn:hilbertnichols}. Also, $\car(\lambda)=\lambda q^0$ if $\lambda\in\Lambda_L$ and $\car(\lambda)=\car(\B)\ot\lambda$ when $\lambda\in\Lambda_V$, cf.~\eqref{caracternichols}.

Let us set $\Lambda'\coloneq\Lambda\setminus(\Lambda_L\cup \Lambda_V)$; it inherits a  decomposition 
\begin{align}\label{eqn:Lambda-decomp}
	\Lambda'=\Lambda_\tau'\sqcup\Lambda_\rho'\sqcup\Lambda_\chi'\sqcup\Lambda_\eta'.
\end{align}

\subsection{Hilbert series}\label{sec:hilbert}

We compute the Hilbert series and the dimension of every simple $\D$-module. This is done in \com{socle.gi} as explained above.

Let us first extract the information about $\Lambda_L\cup\Lambda_V$.
\begin{lemma}
	The following holds:
	\begin{align*}
		\Lambda_L&= \{M(0,\tau_{00}), M(1,\tau_{10})\}, \\
		\Lambda_V&=\{M(0,\tau_{10}),
		M(1,\tau_{00}),
		M(0,\rho_{1}),
		M(1,\rho_{0}),
		\\
		&\qquad M(0,\chi_{(0,0,1)}), M(0,\chi_{(0,1,1)}),
		M(1,\chi_{(0,0,0)}),
		M(1,\chi_{(0,1,0)})
		\}.
	\end{align*}
\end{lemma}
\begin{proof}
	Computed with \texttt{socle.gi}.
\end{proof}
\begin{proposition}\label{pro:verma-simple}
	The following holds.
	\begin{enumerate}[leftmargin=*]
		\item Assume $\lambda\in \Lambda_\tau'$.
		\begin{itemize}[leftmargin=*]
			\item[(i)] If $\lambda\in\{M(0,\tau_{12}),M(0,\tau_{11}),M(1,\tau_{01}),M(1,\tau_{02})\}   \subset\Lambda_\tau'$, then
			\[
			\H(\lambda)=t^{-3} + 4t^{-2} + 4t^{-1} + 1, \quad \dim \L(\lambda)=10.
			\]
			\item[(ii)] If $\lambda\in\{M(0,\tau_{01}),M(0,\tau_{02}),M(1,\tau_{12}),M(1,\tau_{11})\}   \subset\Lambda_\tau'$, then
			\[
			\H(\lambda)=t^{-6} + 4t^{-5} + 8t^{-4} + 10t^{-3} + 8t^{-2} + 4t^{-1} + 1, \quad \dim \L(\lambda)=36.
			\]
		\end{itemize}
		\item Assume $\lambda\in \Lambda_\rho'=\{M(0,\rho_0),M(1,\rho_1)\}$. Then
		\[
		\H(\lambda)=3t^{-6} + 8t^{-5} + 12t^{-4} + 12t^{-3} + 12t^{-2} + 8t^{-1} + 3, \quad \dim \L(\lambda)=58.
		\]
		\item  Assume $\lambda\in \Lambda_\chi'$.
		\begin{itemize}[leftmargin=*]
			\item[(i)] If $\lambda\in\{M(0,\chi_{(0,0,0)}),M(0,\chi_{(0,1,0)}),M(1,\chi_{(0,0,1)}),M(1,\chi_{(0,1,1)})\}$, then
			\[
			\H(\lambda)=3t^{-6} + 8t^{-5} + 12t^{-4} + 12t^{-3} + 12t^{-2} + 8t^{-1} + 3, \quad \dim \L(\lambda)=58.
			\]
			\item[(ii)] If $\lambda\in\{M(0,\chi_{(1,0,1)}),M(0,\chi_{(1,1,1)}),M(1,\chi_{(1,0,0)}),M(1,\chi_{(1,1,0)})\}$, then
			\[
			\H(\lambda)=3t^{-3} + 8t^{-2} + 8t^{-1} + 3, \quad \dim \L(\lambda)=22.
			\]
			\item[(iii)] If $\lambda\in\{M(0,\chi_{(1,0,0)}),M(0,\chi_{(1,1,0)}),M(1,\chi_{(1,0,1)}),M(1,\chi_{(1,1,1)})\}$, then
			\[
			\H(\lambda)=3t^{-6} + 12t^{-5} + 24t^{-4} + 30t^{-3} + 24t^{-2} + 12t^{-1} + 3, \quad \dim \L(\lambda)=108.
			\]
		\end{itemize}
		\item Assume $\lambda\in\Lambda_\eta'=\Lambda_\eta$. Then
		\begin{itemize}[leftmargin=*]
			\item[(i)] If $\lambda\in \{M(1,\eta^2_{1}), M(1,\eta^2_{5}),M(0,\eta^2_{2}), M(0,\eta^2_{4})\}$, then $\dim \L(\lambda)=48$,
			\begin{align*}
				\H(\lambda)&=4t^{-4} + 12t^{-3} + 16t^{-2} + 12t^{-1} + 4.
			\end{align*}
			\item[(ii)]If $\lambda\in\{M(1,\eta^2_{2}), M(1,\eta^2_{4}),M(0,\eta^2_{1}), M(0,\eta^2_{5})\}$, then $\dim \L(\lambda)=192$,
			\begin{align*}
				\H(\lambda)&=4t^{-7} + 16t^{-6} + 32t^{-5} + 44t^{-4} + 44t^{-3} + 32t^{-2} + 16t^{-1} + 4.
			\end{align*}
			\item[(iii)] If $\lambda\in \{M(1,\eta^2_{3}), M(0,\eta^2_{0})\}$, then $\dim \L(\lambda)=35$,
			\begin{align*}
				\H(\lambda)&=4t^{-4} + 8t^{-3} + 11t^{-2} + 8t^{-1} + 4.
			\end{align*}
			\item[(iv)] If $\lambda\in \{M(1,\eta^2_{0}), M(0,\eta^2_{3})\}$, then $\dim \L(\lambda)=172$,
			\begin{align*}
				\H(\lambda)&=4t^{-7} + 16t^{-6} + 30t^{-5} + 36t^{-4} + 36t^{-3} + 30t^{-2} + 16t^{-1} + 4.
			\end{align*}
			\item[(v)] If $\lambda\in \{M(0,\eta^1_{0}), M(1,\eta^1_{3})\}$, then $\dim \L(\lambda)=14$,
			\begin{align*}
				\H(\lambda)&=4t^{-2} + 6t^{-1} + 4.
			\end{align*}
			\item[(vi)] If $\lambda\in \{M(0,\eta^1_{1}), M(0,\eta^1_{5}),M(1,\eta^1_{2}), M(1,\eta^1_{4})\}$, then $\dim \L(\lambda)=96$,
			\begin{align*}
				\H(\lambda)&=4t^{-5} + 16t^{-4} + 28t^{-3} + 28t^{-2} + 16t^{-1} + 4.
			\end{align*}
			\item[(vii)] If $\lambda\in \{M(0,\eta^1_{2}), M(0,\eta^1_{4}),M(1,\eta^1_{1}), M(1,\eta^1_{5})\}$, then $\dim \L(\lambda)=240$,
			\begin{align*}
				\H(\lambda)&=4t^{-8} + 16t^{-7} + 32t^{-6} + 44t^{-5} + 48t^{-4} + 44t^{-3} + 32t^{-2} + 16t^{-1} + 4.
			\end{align*}
			\item[(viii)] If $\lambda\in\{M(0,\eta^1_{3}),M(1,\eta^1_{0})\}$, then $\dim \L(\lambda)=52$,
			\begin{align*}
				\H(\lambda)&=4t^{-5} + 10t^{-4} + 12t^{-3} + 12t^{-2} + 10t^{-1} + 4.
			\end{align*}
		\end{itemize}
	\end{enumerate}
	In particular, $\H(\lambda)$ is palindromic for every $\lambda\in \Lambda$.
\end{proposition}
\begin{proof}
	Computed with \texttt{socle.gi}.
\end{proof}

\subsection{Characters}\label{sec:chars}

Let us now compute the characters $\car(\lambda)=\car\L(\lambda)$ for every $\lambda\in\Lambda'=\Lambda_\tau'\sqcup\dots\sqcup\Lambda_\eta'\subset\Lambda$ as in \eqref{eqn:Lambda-decomp}.
We also compute the character of the Nichols algebra $\B$, which coincides with $\car(\V(\lambda_1))$:
\begin{align}
	\notag	\car(\B)
	= &\underline{10} q^{-9}
	+ \underline{39} q^{-8}
	+ (\underline{34}+\underline{38})q^{-7}
	+ (\underline{3}+\underline{5}+\underline{13}+\underline{17}+\underline{19})q^{-6}\\
	\label{caracternichols}	&+ (\underline{52}+\underline{54}+\underline{56})q^{-5}
	+ (\underline{45}+\underline{47}+\underline{49})q^{-4}\\
	\notag	&+ (\underline{8}+\underline{12}+\underline{16}+\underline{26}+\underline{28})q^{-3}
	+ (\underline{41}+\underline{43}) q^{-2}
	+ \underline{36}q^{-1}+\underline{1}q^0.
\end{align}
This information is also obtained with \com{socle.gi}.
\begin{remark}
	It is easy to check that $\beta_{\top}=\underline{10}=M (1, \tau_{10})$ is self-dual.
\end{remark}
We write $\car(s, X)$ for $\car(M (s, X))$, $s,X$ as appropriate.
\subsubsection{Case $\lambda\in \Lambda_\tau'$}\label{sec:char-3}

\begin{align*}
	\car(0,\tau_{12})
	&=\underline{9}\,q^{-3}+\underline{40}\,q^{-2}+\underline{35}\,q^{-1}+\underline{2}\,q^0.\\
	\car(0,\tau_{01})
	&=\underline{5}\,q^{-6}+\underline{56}\,q^{-5}+(\underline{45}+\underline{49})q^{-4}+(\underline{10}+\underline{16}+\underline{26}+\underline{28})q^{-3}\\
	&\quad+(\underline{39}+\underline{41})q^{-2}+\underline{34}\,q^{-1}+\underline{3}\,q^0.\\
	\car(0,\tau_{02})
	&=\underline{3}\,q^{-6}+\underline{52}\,q^{-5}+(\underline{45}+\underline{47})q^{-4}+(\underline{10}+\underline{16}+\underline{26}+\underline{28})q^{-3}\\
	&\quad+(\underline{39}+\underline{43})q^{-2}+\underline{38}\,q^{-1}+\underline{5}\,q^0.\\
	\car(0,\tau_{11})
	&=\underline{11}\,q^{-3}+\underline{44}\,q^{-2}+\underline{37}\,q^{-1}+\underline{6}\,q^0.\\
	\car(1,\tau_{12})
	&=\underline{12}\,q^{-6}+\underline{43}\,q^{-5}+(\underline{36}+\underline{38})q^{-4}+(\underline{1}+\underline{13}+\underline{17}+\underline{19})q^{-3}\\
	&\quad+(\underline{52}+\underline{54})q^{-2}+\underline{47}\,q^{-1}+\underline{8}\,q^0.\\
	\car(1,\tau_{01})
	&=\underline{2}\,q^{-3}+\underline{53}\,q^{-2}+\underline{46}\,q^{-1}+\underline{9}\,q^0.\\
	\car(1,\tau_{02})
	&=\underline{6}\,q^{-3}+\underline{55}\,q^{-2}+\underline{50}\,q^{-1}+\underline{11}\,q^0.\\
	\car(1,\tau_{11})
	&=\underline{8}\,q^{-6}+\underline{41}\,q^{-5}+(\underline{34}+\underline{36})q^{-4}+(\underline{1}+\underline{13}+\underline{17}+\underline{19})q^{-3}\\
	&\quad+(\underline{54}+\underline{56})q^{-2}+\underline{49}\,q^{-1}+\underline{12}\,q^0.
\end{align*}

\subsubsection{Case $\lambda\in \Lambda_\rho'$}

\begin{align*}
	\car(0,\rho_{0})
	&=\underline{13}\,q^{-6}+(\underline{52}+\underline{56})q^{-5}+(\underline{45}+\underline{47}+\underline{49})q^{-4}\\
	&\quad+(2\cdot\underline{16}+\underline{30}+\underline{32})q^{-3}+(\underline{39}+\underline{41}+\underline{43})q^{-2}+(\underline{34}+\underline{38})q^{-1}\\
	&\quad+\underline{13}\,q^0.\\
	\car(1,\rho_{1})
	&=\underline{16}\,q^{-6}+(\underline{41}+\underline{43})q^{-5}+(\underline{34}+\underline{36}+\underline{38})q^{-4}\\
	&\quad+(2\cdot\underline{13}+\underline{21}+\underline{23})q^{-3}+(\underline{52}+\underline{54}+\underline{56})q^{-2}+(\underline{47}+\underline{49})q^{-1}\\
	&\quad+\underline{16}\,q^0.
\end{align*}

\subsubsection{Case $\lambda\in \Lambda_\chi'$}

\begin{align*}
	\car(0,\chi_{(0,0,0)})
	&=\underline{17}\,q^{-6}+(\underline{52}+\underline{56})q^{-5}+(\underline{45}+\underline{47}+\underline{49})q^{-4}\\
	&\quad+(2\cdot\underline{26}+\underline{30}+\underline{32})q^{-3}+(\underline{39}+\underline{41}+\underline{43})q^{-2}\\
	&\quad+(\underline{34}+\underline{38})q^{-1}+\underline{17}\,q^0.\\
	\car(0,\chi_{(0,1,0)})
	&=\underline{19}\,q^{-6}+(\underline{52}+\underline{56})q^{-5}+(\underline{45}+\underline{47}+\underline{49})q^{-4}\\
	&\quad+(2\cdot\underline{28}+\underline{30}+\underline{32})q^{-3}+(\underline{39}+\underline{41}+\underline{43})q^{-2}\\
	&\quad+(\underline{34}+\underline{38})q^{-1}+\underline{19}\,q^0.\\
	\car(0,\chi_{(1,0,0)})
	&=\underline{23}\,q^{-6}+(\underline{52}+\underline{54}+\underline{56})q^{-5}+2(\underline{45}+\underline{47}+\underline{49})q^{-4}\\
	&\quad+2(\underline{16}+\underline{26}+\underline{28}+\underline{30}+\underline{32})q^{-3}+2(\underline{39}+\underline{41}+\underline{43})q^{-2}\\
	&\quad+(\underline{34}+\underline{36}+\underline{38})q^{-1}+\underline{21}\,q^0.\\
	\car(0,\chi_{(1,0,1)})
	&=\underline{31}\,q^{-3}+(\underline{40}+\underline{44})q^{-2}+(\underline{35}+\underline{37})q^{-1}+\underline{22}\,q^0.\\
	\car(0,\chi_{(1,1,0)})
	&=\underline{21}\,q^{-6}+(\underline{52}+\underline{54}+\underline{56})q^{-5}+2(\underline{45}+\underline{47}+\underline{49})q^{-4}\\
	&\quad+2(\underline{16}+\underline{26}+\underline{28}+\underline{30}+\underline{32})q^{-3}+2(\underline{39}+\underline{41}+\underline{43})q^{-2}\\
	&\quad+(\underline{34}+\underline{36}+\underline{38})q^{-1}+\underline{23}\,q^0.\\
	\car(0,\chi_{(1,1,1)})
	&=\underline{29}\,q^{-3}+(\underline{40}+\underline{44})q^{-2}+(\underline{35}+\underline{37})q^{-1}+\underline{24}\,q^0.\\
	\car(1,\chi_{(0,0,1)})
	&=\underline{26}\,q^{-6}+(\underline{41}+\underline{43})q^{-5}+(\underline{34}+\underline{36}+\underline{38})q^{-4}\\
	&\quad+(2\cdot\underline{17}+\underline{21}+\underline{23})q^{-3}+(\underline{52}+\underline{54}+\underline{56})q^{-2}\\
	&\quad+(\underline{47}+\underline{49})q^{-1}+\underline{26}\,q^0.\\
	\car(1,\chi_{(0,1,1)})
	&=\underline{28}\,q^{-6}+(\underline{41}+\underline{43})q^{-5}+(\underline{34}+\underline{36}+\underline{38})q^{-4}\\
	&\quad+(2\cdot\underline{19}+\underline{21}+\underline{23})q^{-3}+(\underline{52}+\underline{54}+\underline{56})q^{-2}\\
	&\quad+(\underline{47}+\underline{49})q^{-1}+\underline{28}\,q^0.\\
	\car(1,\chi_{(1,0,0)})
	&=\underline{24}\,q^{-3}+(\underline{53}+\underline{55})q^{-2}+(\underline{46}+\underline{50})q^{-1}+\underline{29}\,q^0.\\
	\car(1,\chi_{(1,0,1)})
	&=\underline{32}\,q^{-6}+(\underline{39}+\underline{41}+\underline{43})q^{-5}+2(\underline{34}+\underline{36}+\underline{38})q^{-4}\\
	&\quad+2(\underline{13}+\underline{17}+\underline{19}+\underline{21}+\underline{23})q^{-3}+2(\underline{52}+\underline{54}+\underline{56})q^{-2}\\
	&\quad+(\underline{45}+\underline{47}+\underline{49})q^{-1}+\underline{30}\,q^0.\\
	\car(1,\chi_{(1,1,0)})
	&=\underline{22}\,q^{-3}+(\underline{53}+\underline{55})q^{-2}+(\underline{46}+\underline{50})q^{-1}+\underline{31}\,q^0.\\
	\car(1,\chi_{(1,1,1)})
	&=\underline{30}\,q^{-6}+(\underline{39}+\underline{41}+\underline{43})q^{-5}+2(\underline{34}+\underline{36}+\underline{38})q^{-4}\\
	&\quad+2(\underline{13}+\underline{17}+\underline{19}+\underline{21}+\underline{23})q^{-3}+2(\underline{52}+\underline{54}+\underline{56})q^{-2}\\
	&\quad+(\underline{45}+\underline{47}+\underline{49})q^{-1}+\underline{32}\,q^0.
\end{align*}

\subsubsection{Case $\lambda\in \Lambda_\eta'$}

\begin{align*}
	\car(1,\eta^2_{0})
	&=\underline{42}\,q^{-7}+(2\cdot\underline{33}+\underline{35}+\underline{37})q^{-6}\\
	&\quad+2(\underline{14}+\underline{18}+\underline{20}+\underline{22}+\underline{24})q^{-5}+3(\underline{51}+\underline{53}+\underline{55})q^{-4}\\
	&\quad+3(\underline{46}+\underline{48}+\underline{50})q^{-3}+2(\underline{15}+\underline{25}+\underline{27}+\underline{29}+\underline{31})q^{-2}\\
	&\quad+(\underline{40}+2\cdot\underline{42}+\underline{44})q^{-1}+\underline{33}\,q^0.\\
	\car(1,\eta^2_{1})
	&=\underline{56}\,q^{-4}+(\underline{45}+2\cdot\underline{47})q^{-3}+(\underline{10}+\underline{16}+\underline{26}+\underline{28}+\underline{30}+\underline{32})q^{-2}\\
	&\quad+(\underline{39}+2\cdot\underline{43})q^{-1}+\underline{34}\,q^0.\\
	\car(1,\eta^2_{2})
	&=\underline{40}\,q^{-7}+(\underline{33}+\underline{35}+2\cdot\underline{37})q^{-6}\\
	&\quad+(\underline{2}+\underline{4}+2\cdot\underline{14}+2\cdot\underline{18}+2\cdot\underline{20}+2\cdot\underline{22}+2\cdot\underline{24})q^{-5}\\
	&\quad+(4\cdot\underline{51}+4\cdot\underline{53}+3\cdot\underline{55})q^{-4}+(4\cdot\underline{46}+4\cdot\underline{48}+3\cdot\underline{50})q^{-3}\\
	&\quad+(\underline{7}+\underline{9}+2\cdot\underline{15}+2\cdot\underline{25}+2\cdot\underline{27}+2\cdot\underline{29}+2\cdot\underline{31})q^{-2}\\
	&\quad+(\underline{40}+\underline{42}+2\cdot\underline{44})q^{-1}+\underline{35}\,q^0.\\
	\car(1,\eta^2_{3})
	&=\underline{54}\,q^{-4}+(\underline{47}+\underline{49})q^{-3}+(\underline{8}+\underline{12}+\underline{16}+\underline{26}+\underline{28})q^{-2}\\
	&\quad+(\underline{41}+\underline{43})q^{-1}+\underline{36}\,q^0.\\
	\car(1,\eta^2_{4})
	&=\underline{44}\,q^{-7}+(\underline{33}+2\cdot\underline{35}+\underline{37})q^{-6}\\
	&\quad+(\underline{4}+\underline{6}+2\cdot\underline{14}+2\cdot\underline{18}+2\cdot\underline{20}+2\cdot\underline{22}+2\cdot\underline{24})q^{-5}\\
	&\quad+(4\cdot\underline{51}+3\cdot\underline{53}+4\cdot\underline{55})q^{-4}+(3\cdot\underline{46}+4\cdot\underline{48}+4\cdot\underline{50})q^{-3}\\
	&\quad+(\underline{7}+\underline{11}+2\cdot\underline{15}+2\cdot\underline{25}+2\cdot\underline{27}+2\cdot\underline{29}+2\cdot\underline{31})q^{-2}\\
	&\quad+(2\cdot\underline{40}+\underline{42}+\underline{44})q^{-1}+\underline{37}\,q^0.\\
	\car(1,\eta^2_{5})
	&=\underline{52}\,q^{-4}+(\underline{45}+2\cdot\underline{49})q^{-3}+(\underline{10}+\underline{16}+\underline{26}+\underline{28}+\underline{30}+\underline{32})q^{-2}\\
	&\quad+(\underline{39}+2\cdot\underline{41})q^{-1}+\underline{38}\,q^0.\\
	\car(0,\eta^1_{0})
	&=\underline{45}\,q^{-2}+(\underline{30}+\underline{32})q^{-1}+\underline{39}\,q^0.\\
	\car(0,\eta^1_{1})
	&=\underline{35}\,q^{-5}+(\underline{2}+\underline{14}+\underline{18}+\underline{20}+\underline{22}+\underline{24})q^{-4}\\
	&\quad+(3\cdot\underline{51}+2\cdot\underline{53}+2\cdot\underline{55})q^{-3}+(2\cdot\underline{46}+3\cdot\underline{48}+2\cdot\underline{50})q^{-2}\\
	&\quad+(\underline{9}+\underline{15}+\underline{25}+\underline{27}+\underline{29}+\underline{31})q^{-1}+\underline{40}\,q^0.\\
	\car(0,\eta^1_{2})
	&=\underline{49}\,q^{-8}+(\underline{12}+\underline{16}+\underline{26}+\underline{28}+\underline{30}+\underline{32})q^{-7}\\
	&\quad+(3\cdot\underline{39}+3\cdot\underline{41}+2\cdot\underline{43})q^{-6}+(3\cdot\underline{34}+4\cdot\underline{36}+4\cdot\underline{38})q^{-5}\\
	&\quad+(\underline{1}+\underline{3}+\underline{5}+3\cdot\underline{13}+3\cdot\underline{17}+3\cdot\underline{19}+3\cdot\underline{21}+3\cdot\underline{23})q^{-4}\\
	&\quad+(4\cdot\underline{52}+4\cdot\underline{54}+3\cdot\underline{56})q^{-3}+(3\cdot\underline{45}+2\cdot\underline{47}+3\cdot\underline{49})q^{-2}\\
	&\quad+(\underline{8}+\underline{16}+\underline{26}+\underline{28}+\underline{30}+\underline{32})q^{-1}+\underline{41}\,q^0.\\
	\car(0,\eta^1_{3})
	&=\underline{33}\,q^{-5}+(\underline{4}+\underline{14}+\underline{18}+\underline{20})q^{-4}+(\underline{51}+\underline{53}+\underline{55})q^{-3}\\
	&\quad+(\underline{46}+\underline{48}+\underline{50})q^{-2}+(\underline{7}+\underline{15}+\underline{25}+\underline{27})q^{-1}+\underline{42}\,q^0.\\
	\car(0,\eta^1_{4})
	&=\underline{47}\,q^{-8}+(\underline{8}+\underline{16}+\underline{26}+\underline{28}+\underline{30}+\underline{32})q^{-7}\\
	&\quad+(3\cdot\underline{39}+2\cdot\underline{41}+3\cdot\underline{43})q^{-6}+(4\cdot\underline{34}+4\cdot\underline{36}+3\cdot\underline{38})q^{-5}\\
	&\quad+(\underline{1}+\underline{3}+\underline{5}+3\cdot\underline{13}+3\cdot\underline{17}+3\cdot\underline{19}+3\cdot\underline{21}+3\cdot\underline{23})q^{-4}\\
	&\quad+(3\cdot\underline{52}+4\cdot\underline{54}+4\cdot\underline{56})q^{-3}+(3\cdot\underline{45}+3\cdot\underline{47}+2\cdot\underline{49})q^{-2}\\
	&\quad+(\underline{12}+\underline{16}+\underline{26}+\underline{28}+\underline{30}+\underline{32})q^{-1}+\underline{43}\,q^0.\\
	\car(0,\eta^1_{5})
	&=\underline{37}\,q^{-5}+(\underline{6}+\underline{14}+\underline{18}+\underline{20}+\underline{22}+\underline{24})q^{-4}\\
	&\quad+(3\cdot\underline{51}+2\cdot\underline{53}+2\cdot\underline{55})q^{-3}+(2\cdot\underline{46}+3\cdot\underline{48}+2\cdot\underline{50})q^{-2}\\
	&\quad+(\underline{11}+\underline{15}+\underline{25}+\underline{27}+\underline{29}+\underline{31})q^{-1}+\underline{44}\,q^0.\\
	\car(0,\eta^2_{0})
	&=\underline{39}\,q^{-4}+(\underline{34}+\underline{38})q^{-3}+(\underline{3}+\underline{5}+\underline{13}+\underline{17}+\underline{19})q^{-2}\\
	&\quad+(\underline{52}+\underline{56})q^{-1}+\underline{45}\,q^0.\\
	\car(0,\eta^2_{1})
	&=\underline{53}\,q^{-7}+(\underline{46}+\underline{48}+2\cdot\underline{50})q^{-6}\\
	&\quad+(\underline{7}+\underline{9}+2\cdot\underline{15}+2\cdot\underline{25}+2\cdot\underline{27}+2\cdot\underline{29}+2\cdot\underline{31})q^{-5}\\
	&\quad+(4\cdot\underline{40}+4\cdot\underline{42}+3\cdot\underline{44})q^{-4}+(4\cdot\underline{33}+4\cdot\underline{35}+3\cdot\underline{37})q^{-3}\\
	&\quad+(\underline{2}+\underline{4}+2\cdot\underline{14}+2\cdot\underline{18}+2\cdot\underline{20}+2\cdot\underline{22}+2\cdot\underline{24})q^{-2}\\
	&\quad+(\underline{51}+\underline{53}+2\cdot\underline{55})q^{-1}+\underline{46}\,q^0.\\
	\car(0,\eta^2_{2})
	&=\underline{43}\,q^{-4}+(2\cdot\underline{34}+\underline{36})q^{-3}+(\underline{1}+\underline{13}+\underline{17}+\underline{19}+\underline{21}+\underline{23})q^{-2}\\
	&\quad+(\underline{54}+2\cdot\underline{56})q^{-1}+\underline{47}\,q^0.\\
	\car(0,\eta^2_{3})
	&=\underline{51}\,q^{-7}+(\underline{46}+2\cdot\underline{48}+\underline{50})q^{-6}\\
	&\quad+2(\underline{15}+\underline{25}+\underline{27}+\underline{29}+\underline{31})q^{-5}+3(\underline{40}+\underline{42}+\underline{44})q^{-4}\\
	&\quad+3(\underline{33}+\underline{35}+\underline{37})q^{-3}+2(\underline{14}+\underline{18}+\underline{20}+\underline{22}+\underline{24})q^{-2}\\
	&\quad+(2\cdot\underline{51}+\underline{53}+\underline{55})q^{-1}+\underline{48}\,q^0.\\
	\car(0,\eta^2_{4})
	&=\underline{41}\,q^{-4}+(\underline{36}+2\cdot\underline{38})q^{-3}+(\underline{1}+\underline{13}+\underline{17}+\underline{19}+\underline{21}+\underline{23})q^{-2}\\
	&\quad+(2\cdot\underline{52}+\underline{54})q^{-1}+\underline{49}\,q^0.\\
	\car(0,\eta^2_{5})
	&=\underline{55}\,q^{-7}+(2\cdot\underline{46}+\underline{48}+\underline{50})q^{-6}\\
	&\quad+(\underline{7}+\underline{11}+2\cdot\underline{15}+2\cdot\underline{25}+2\cdot\underline{27}+2\cdot\underline{29}+2\cdot\underline{31})q^{-5}\\
	&\quad+(3\cdot\underline{40}+4\cdot\underline{42}+4\cdot\underline{44})q^{-4}+(4\cdot\underline{33}+3\cdot\underline{35}+4\cdot\underline{37})q^{-3}\\
	&\quad+(\underline{4}+\underline{6}+2\cdot\underline{14}+2\cdot\underline{18}+2\cdot\underline{20}+2\cdot\underline{22}+2\cdot\underline{24})q^{-2}\\
	&\quad+(\underline{51}+2\cdot\underline{53}+\underline{55})q^{-1}+\underline{50}\,q^0.\\
	\car(1,\eta^1_{0})
	&=\underline{48}\,q^{-5}+(\underline{7}+\underline{15}+\underline{25}+\underline{27})q^{-4}+(\underline{40}+\underline{42}+\underline{44})q^{-3}\\
	&\quad+(\underline{33}+\underline{35}+\underline{37})q^{-2}+(\underline{4}+\underline{14}+\underline{18}+\underline{20})q^{-1}+\underline{51}\,q^0.\\
	\car(1,\eta^1_{1})
	&=\underline{38}\,q^{-8}+(\underline{5}+\underline{13}+\underline{17}+\underline{19}+\underline{21}+\underline{23})q^{-7}\\
	&\quad+(3\cdot\underline{52}+3\cdot\underline{54}+2\cdot\underline{56})q^{-6}+(4\cdot\underline{45}+3\cdot\underline{47}+4\cdot\underline{49})q^{-5}\\
	&\quad+(\underline{8}+\underline{10}+\underline{12}+3\cdot\underline{16}+3\cdot\underline{26}+3\cdot\underline{28}+3\cdot\underline{30}+3\cdot\underline{32})q^{-4}\\
	&\quad+(4\cdot\underline{39}+4\cdot\underline{41}+3\cdot\underline{43})q^{-3}+(2\cdot\underline{34}+3\cdot\underline{36}+3\cdot\underline{38})q^{-2}\\
	&\quad+(\underline{3}+\underline{13}+\underline{17}+\underline{19}+\underline{21}+\underline{23})q^{-1}+\underline{52}\,q^0.\\
	\car(1,\eta^1_{2})
	&=\underline{46}\,q^{-5}+(\underline{9}+\underline{15}+\underline{25}+\underline{27}+\underline{29}+\underline{31})q^{-4}\\
	&\quad+(2\cdot\underline{40}+3\cdot\underline{42}+2\cdot\underline{44})q^{-3}+(3\cdot\underline{33}+2\cdot\underline{35}+2\cdot\underline{37})q^{-2}\\
	&\quad+(\underline{2}+\underline{14}+\underline{18}+\underline{20}+\underline{22}+\underline{24})q^{-1}+\underline{53}\,q^0.\\
	\car(1,\eta^1_{3})
	&=\underline{36}\,q^{-2}+(\underline{21}+\underline{23})q^{-1}+\underline{54}\,q^0.\\
	\car(1,\eta^1_{4})
	&=\underline{50}\,q^{-5}+(\underline{11}+\underline{15}+\underline{25}+\underline{27}+\underline{29}+\underline{31})q^{-4}\\
	&\quad+(2\cdot\underline{40}+3\cdot\underline{42}+2\cdot\underline{44})q^{-3}+(3\cdot\underline{33}+2\cdot\underline{35}+2\cdot\underline{37})q^{-2}\\
	&\quad+(\underline{6}+\underline{14}+\underline{18}+\underline{20}+\underline{22}+\underline{24})q^{-1}+\underline{55}\,q^0.\\
	\car(1,\eta^1_{5})
	&=\underline{34}\,q^{-8}+(\underline{3}+\underline{13}+\underline{17}+\underline{19}+\underline{21}+\underline{23})q^{-7}\\
	&\quad+(2\cdot\underline{52}+3\cdot\underline{54}+3\cdot\underline{56})q^{-6}+(4\cdot\underline{45}+4\cdot\underline{47}+3\cdot\underline{49})q^{-5}\\
	&\quad+(\underline{8}+\underline{10}+\underline{12}+3\cdot\underline{16}+3\cdot\underline{26}+3\cdot\underline{28}+3\cdot\underline{30}+3\cdot\underline{32})q^{-4}\\
	&\quad+(4\cdot\underline{39}+3\cdot\underline{41}+4\cdot\underline{43})q^{-3}+(3\cdot\underline{34}+3\cdot\underline{36}+2\cdot\underline{38})q^{-2}\\
	&\quad+(\underline{5}+\underline{13}+\underline{17}+\underline{19}+\underline{21}+\underline{23})q^{-1}+\underline{56}\,q^0.
\end{align*}

\subsection{Separation into blocks}\label{sec:blocks}

Next we characterize the blocks of the category $\Rep\D$. This information actually comes from the 
formulas in the upcoming \S\ref{sec:KLpols}, where 
we write the characters of the Verma modules in terms of the characters of the irreducible modules computed in \S\ref{sec:chars}. This information is presented beforehand here to clarify the subsequent formulas.

\begin{proposition}
	The blocks of $\Rep\D$ can be described as follows.
	\begin{enumerate}
		\item A block of size 12:
		\begin{align*}
			\{\L(0,\tau_{00})&, \L(1,\tau_{10}), \L(0,\rho_{0}), \L(1,\rho_{1}), \L(0,\chi_{(0,0,0)}), \L(0,\chi_{(0,1,0)}),\\
			& \L(1,\chi_{(0,0,1)}), \L(1,\chi_{(0,1,1)}), \L(1,\eta^2_{3}), \L(0,\eta^1_{0}), \L(0,\eta^2_{0}), \L(1,\eta^1_{3})\}.
		\end{align*}
		\item Two blocks of size 6:
		\begin{align*}
			&\{\L(0,\tau_{12}), \L(0,\tau_{11}), \L(1,\chi_{(1,0,0)}),\L(1,\chi_{(1,1,0)}), \L(0,\eta^1_{3}), \L(0,\eta^2_{3})\},\\
			&\{\L(1,\tau_{01}), \L(1,\tau_{02}), \L(0,\chi_{(1,0,1)}),\L(0,\chi_{(1,1,1)}), \L(1,\eta^2_{0}), \L(1,\eta^1_{0})\}.
		\end{align*}
		\item Twelve blocks of size 2:
		\begin{align*}
			&\{\L(0,\tau_{01}), \L(1,\tau_{12})\}, && \{\L(0,\tau_{02}), \L(1,\tau_{11})\}, && \{\L(1,\eta^2_{4}),  \L(1,\eta^1_{2})\},\\
			&\{\L(0,\chi_{(1,1,0)}), \L(1,\chi_{(1,0,1)})\}, && \{\L(1,\eta^2_{1}),  \L(0,\eta^1_{2})\}, && \{\L(1,\eta^2_{2}),  \L(1,\eta^1_{4})\}, \\
			&\{ \L(0,\chi_{(1,0,0)}), \L(1,\chi_{(1,1,1)})\}, && \{\L(1,\eta^2_{5}),  \L(0,\eta^1_{4})\}, && \{\L(0,\eta^1_{1}),  \L(0,\eta^2_{5})\},\\
			&\{\L(0,\eta^1_{5}),  \L(0,\eta^2_{1})\}, && \{\L(0,\eta^2_{2}),  \L(1,\eta^1_{1})\},&& \{\L(0,\eta^2_{4}),  \L(1,\eta^1_{5})\}.
		\end{align*}
		\item The eight singleton blocks $\{\L(\lambda)\}$, for each $\lambda\in \Lambda_V$.
	\end{enumerate}
\end{proposition}
\begin{proof}
	We implement in \com{blocks.gi} the algorithm described in \S\ref{algo:blocks}.
\end{proof}

\subsection{Verma characters in terms of irreducible characters}\label{sec:KLpols}
If $\lambda$ is the $i$th module in our enumeration \S\ref{sec:enumeration}, we write
\[
\epsilon_i\coloneq \vcar(\lambda), \qquad \nu_i\coloneq\car(\lambda).
\]
We implement the idea developed in \S\ref{algo:KLpols} in \com{quantumpols.gi} to write down the Verma characters $\vcar(\lambda)$ in terms of the irreducible characters $\car(\mu)$.
\subsubsection{The principal block}

\begin{align*}
	\epsilon_{1} &= \nu_{1} + q^{-9}\nu_{10} + q^{-1}\nu_{36} + q^{-4}\nu_{45}, \\
	\epsilon_{10}&= q^{-9}\nu_{1} + \nu_{10} + q^{-4}\nu_{36} + q^{-1}\nu_{45},\\
	\epsilon_{13}&= q^{-6}\nu_{1} + q^{-3}\nu_{10} + \nu_{13} + q^{-3}\nu_{16} + q^{-1}\nu_{36} + q^{-2}\nu_{39} + q^{-4}\nu_{45} + q^{-5}\nu_{54},\\
	\epsilon_{16}&= q^{-3}\nu_{1} + q^{-6}\nu_{10} + q^{-3}\nu_{13} + \nu_{16} + q^{-4}\nu_{36} + q^{-5}\nu_{39} + q^{-1}\nu_{45} + q^{-2}\nu_{54},\\
	\epsilon_{17}&= q^{-6}\nu_{1} + q^{-3}\nu_{10} + \nu_{17} + q^{-3}\nu_{26} + q^{-1}\nu_{36} + q^{-2}\nu_{39} + q^{-4}\nu_{45} + q^{-5}\nu_{54},\\
	\epsilon_{19}&= q^{-6}\nu_{1} + q^{-3}\nu_{10} + \nu_{19} + q^{-3}\nu_{28} + q^{-1}\nu_{36} + q^{-2}\nu_{39} + q^{-4}\nu_{45} + q^{-5}\nu_{54},\\
	\epsilon_{26}&= q^{-3}\nu_{1} + q^{-6}\nu_{10} + q^{-3}\nu_{17} + \nu_{26} + q^{-4}\nu_{36} + q^{-5}\nu_{39} + q^{-1}\nu_{45} + q^{-2}\nu_{54},\\
	\epsilon_{28}&= q^{-3}\nu_{1} + q^{-6}\nu_{10} + q^{-3}\nu_{19} + \nu_{28} + q^{-4}\nu_{36} + q^{-5}\nu_{39} + q^{-1}\nu_{45} + q^{-2}\nu_{54},\\
	\epsilon_{36}&= q^{-5}\nu_{1} + q^{-8}\nu_{10} + q^{-2}\nu_{16} + q^{-2}\nu_{26} + q^{-2}\nu_{28} + \nu_{36} + \iota_+(q)\nu_{39}+ q^{-3}\nu_{45},\\
	\epsilon_{39}&= q^{-4}\nu_{1} + q^{-1}(\nu_{10} + \nu_{16} + \nu_{26} + \nu_{28}) + q^{-5}\nu_{36} + \iota_-(q)\nu_{39}+ q^{-2}\nu_{45},\\
	\epsilon_{45}&= q^{-8}\nu_{1} + q^{-5}\nu_{10} + q^{-2}\nu_{13} + q^{-2}\nu_{17} + q^{-2}\nu_{19} + q^{-3}\nu_{36} + \nu_{45} + \iota_+(q)\nu_{54},\\
	\epsilon_{54}&= q^{-1}\nu_{1} + q^{-4}\nu_{10} + q^{-1}(\nu_{13} + \nu_{17} +)\nu_{19} + q^{-2}\nu_{36} + q^{-5}\nu_{45}  + \iota_-(q)\nu_{54}.
\end{align*}
Here $\iota_-(q)\coloneqq 1+2q^{-6}$ and $\iota_+(q)\coloneqq q^{-7}(1+2q^{6})$.

\subsubsection{The blocks of size 6}
\begin{align*}
	\begin{cases}
		\epsilon_{2} = \nu_{2} + q^{-6}\nu_{6} + q^{-2}\nu_{42},\\
		\epsilon_{6} = q^{-6}\nu_{2} + \nu_{6} + q^{-2}\nu_{42},\\
		\epsilon_{29}= \nu_{29} + q^{-6}\nu_{31} + q^{-1}\nu_{48},\\
		\epsilon_{31}= q^{-6}\nu_{29} + \nu_{31} + q^{-1}\nu_{48},\\
		\epsilon_{42}= q^{-4}\nu_{2} + q^{-4}\nu_{6} + q^{-1}\nu_{29}\\
		\quad + q^{-1}\nu_{31} + \nu_{42} + q^{-2}\nu_{48},\\
		\epsilon_{48}= q^{-2}\nu_{2} + q^{-2}\nu_{6} + q^{-5}\nu_{29}\\
		\quad + q^{-5}\nu_{31} + q^{-4}\nu_{42} + \nu_{48}.
	\end{cases}
	&&
	\begin{cases}
		\epsilon_{9} = \nu_{9} + q^{-6}\nu_{11} + q^{-2}\nu_{51},\\
		\epsilon_{11} = q^{-6}\nu_{9} + \nu_{11} + q^{-2}\nu_{51},\\
		\epsilon_{22} = \nu_{22} + q^{-6}\nu_{24} + q^{-1}\nu_{33},\\
		\epsilon_{24} = q^{-6}\nu_{22} + \nu_{24} + q^{-1}\nu_{33},\\
		\epsilon_{33} = q^{-2}\nu_{9} + q^{-2}\nu_{11} + q^{-5}\nu_{22}\\
		\quad + q^{-5}\nu_{24} + \nu_{33} + q^{-4}\nu_{51},\\
		\epsilon_{51} = q^{-4}\nu_{9} + q^{-4}\nu_{11} + q^{-1}\nu_{22} \\
		\quad+ q^{-1}\nu_{24} + q^{-2}\nu_{33} + \nu_{51}.
	\end{cases}
\end{align*}
The right-hand system is the left-hand one under the relabeling
$2\mapsto9,\ 6\mapsto11,\ 29\mapsto22,\ 31\mapsto24,\ 42\mapsto51,\ 48\mapsto33$.

\subsubsection{The blocks of size 2}

\begin{align*}
	&
	\begin{cases}
		\epsilon_{3}=\nu_{3} + q^{-3}\nu_{8},\\
		\epsilon_{8}=q^{-3}\nu_{3} + \nu_{8}.
	\end{cases}
	&&\begin{cases}
		\epsilon_{5} = \nu_{5} + q^{-3}\nu_{12}, \\
		\epsilon_{12}= q^{-3}\nu_{5} + \nu_{12}.
	\end{cases}
	&&\begin{cases}
		\epsilon_{21}= \nu_{21} + q^{-3}\nu_{32}, \\
		\epsilon_{32}= q^{-3}\nu_{21} + \nu_{32}.
	\end{cases}
	\\
	&
	\begin{cases}
		\epsilon_{23}= \nu_{23} + q^{-3}\nu_{30},\\
		\epsilon_{30}= q^{-3}\nu_{23} + \nu_{30}.
	\end{cases}
	&&
	\begin{cases}
		\epsilon_{34}= \nu_{34} + q^{-1}\nu_{41}, \\
		\epsilon_{41}= q^{-5}\nu_{34} + \nu_{41}.
	\end{cases} 
	&&
	\begin{cases}
		\epsilon_{35}= \nu_{35} + q^{-4}\nu_{55}, \\
		\epsilon_{55}= q^{-2}\nu_{35} + \nu_{55}.
	\end{cases}
	\\
	&
	\begin{cases}
		\epsilon_{37}= \nu_{37} + q^{-4}\nu_{53},  \\
		\epsilon_{53}= q^{-2}\nu_{37} + \nu_{53}.
	\end{cases}
	&&
	\begin{cases}
		\epsilon_{38}= \nu_{38} + q^{-1}\nu_{43},\\
		\epsilon_{43}= q^{-5}\nu_{38} + \nu_{43}.
	\end{cases}
	&&\begin{cases}
		\epsilon_{40}= \nu_{40} + q^{-2}\nu_{50}, \\
		\epsilon_{50}= q^{-4}\nu_{40} + \nu_{50}.
	\end{cases}
	\\
	&
	\begin{cases}
		\epsilon_{44}= \nu_{44} + q^{-2}\nu_{46}, \\
		\epsilon_{46}= q^{-4}\nu_{44} + \nu_{46}.
	\end{cases}
	&&
	\begin{cases}
		\epsilon_{47}= \nu_{47} + q^{-1}\nu_{52}, \\
		\epsilon_{52}= q^{-5}\nu_{47} + \nu_{52}.
	\end{cases}
	&&\begin{cases}
		\epsilon_{49}= \nu_{49} + q^{-1}\nu_{56},\\
		\epsilon_{56}= q^{-5}\nu_{49} + \nu_{56}.
	\end{cases}
\end{align*}
Each block $\{a,b\}$ satisfies $\epsilon_a=\nu_a+q^{-k}\nu_b$, $\epsilon_b=q^{k-6}\nu_a+\nu_b$ for some $k\in\I_4$.

\subsection{Inversion}\label{sec:KLseries}

We can invert the relations above to obtain each irreducible $\car(\lambda)$ in terms of the characters of the Verma modules. We fix
\[
\d=(1-q^{-6})^{-1}.
\]
The information is also obtained in \com{quantumpols.gi}.

\subsubsection{The block of size 12}
{\small
	\begin{align*}
		\nu_{1} &= \mathfrak{d}^{3}\Big((1+2q^{-6})\epsilon_{1} + \fix{(-2q^{-3}-q^{-9})\epsilon_{10}} + q^{-6}\epsilon_{13} - q^{-3}\epsilon_{16} \\ 
		&  + q^{-6}\epsilon_{17} + q^{-6}\epsilon_{19} - q^{-3}\epsilon_{26} - q^{-3}\epsilon_{28} \\ 
		&  + \fix{(-q^{-1}-2q^{-7})\epsilon_{36}} + (2q^{-2}+q^{-8})\epsilon_{39} + 3q^{-4}\epsilon_{45} - 3q^{-5}\epsilon_{54}\Big). \\
		\nu_{10} &= \mathfrak{d}^{3}\Big(\fix{(-2q^{-3}-q^{-9})\epsilon_{1}} + (1+2q^{-6})\epsilon_{10} - q^{-3}\epsilon_{13} + q^{-6}\epsilon_{16} \\ 
		&  - q^{-3}\epsilon_{17} - q^{-3}\epsilon_{19} + q^{-6}\epsilon_{26} + q^{-6}\epsilon_{28} \\ 
		&  + 3q^{-4}\epsilon_{36} - 3q^{-5}\epsilon_{39} + \fix{(-q^{-1}-2q^{-7})\epsilon_{45}} + (2q^{-2}+q^{-8})\epsilon_{54}\Big). \\
		\nu_{13} &= \mathfrak{d}^{3}\Big((4q^{-6}+2q^{-12})\epsilon_{1} + \fix{(-2q^{-3}-4q^{-9})\epsilon_{10}} + (1+q^{-12})\epsilon_{13}  \\ 
		& + \fix{(-q^{-3}-q^{-15})\epsilon_{16}} + 2q^{-6}\epsilon_{17} + 2q^{-6}\epsilon_{19} - 2q^{-9}\epsilon_{26} - 2q^{-9}\epsilon_{28} \\ 
		&  + \fix{(-q^{-1}-4q^{-7}-q^{-13})\epsilon_{36}} + (q^{-2}+4q^{-8}+q^{-14})\epsilon_{39} + (2q^{-4}+4q^{-10})\epsilon_{45} \\
		&+ \fix{(-4q^{-5}-2q^{-11})\epsilon_{54}}\Big). \\
		\nu_{16} &= \mathfrak{d}^{3}\Big(\fix{(-2q^{-3}-4q^{-9})\epsilon_{1}} + (4q^{-6}+2q^{-12})\epsilon_{10} + \fix{(-q^{-3}-q^{-15})\epsilon_{13}}  \\ 
		&  + (1+q^{-12})\epsilon_{16}- 2q^{-9}\epsilon_{17} - 2q^{-9}\epsilon_{19} + 2q^{-6}\epsilon_{26} + 2q^{-6}\epsilon_{28} \\ 
		&  + (2q^{-4}+4q^{-10})\epsilon_{36} + \fix{(-4q^{-5}-2q^{-11})\epsilon_{39}} + \fix{(-q^{-1}-4q^{-7}-q^{-13})\epsilon_{45}} \\
		&+ (q^{-2}+4q^{-8}+q^{-14})\epsilon_{54}\Big). \\
		\nu_{17} &= \mathfrak{d}^{3}\Big((4q^{-6}+2q^{-12})\epsilon_{1} + \fix{(-2q^{-3}-4q^{-9})\epsilon_{10}} + 2q^{-6}\epsilon_{13} - 2q^{-9}\epsilon_{16} \\ 
		&  + (1+q^{-12})\epsilon_{17} + 2q^{-6}\epsilon_{19} + \fix{(-q^{-3}-q^{-15})\epsilon_{26}} - 2q^{-9}\epsilon_{28} \\ 
		&  + \fix{(-q^{-1}-4q^{-7}-q^{-13})\epsilon_{36}} + (q^{-2}+4q^{-8}+q^{-14})\epsilon_{39} + (2q^{-4}+4q^{-10})\epsilon_{45}\\
		& + \fix{(-4q^{-5}-2q^{-11})\epsilon_{54}}\Big). \\
		\nu_{19} &= \mathfrak{d}^{3}\Big((4q^{-6}+2q^{-12})\epsilon_{1} + \fix{(-2q^{-3}-4q^{-9})\epsilon_{10}} + 2q^{-6}\epsilon_{13} - 2q^{-9}\epsilon_{16} \\ 
		&  + 2q^{-6}\epsilon_{17} + (1+q^{-12})\epsilon_{19} - 2q^{-9}\epsilon_{26} + \fix{(-q^{-3}-q^{-15})\epsilon_{28}} \\ 
		&  + \fix{(-q^{-1}-4q^{-7}-q^{-13})\epsilon_{36}} + (q^{-2}+4q^{-8}+q^{-14})\epsilon_{39} + (2q^{-4}+4q^{-10})\epsilon_{45}\\
		& + \fix{(-4q^{-5}-2q^{-11})\epsilon_{54}}\Big). \\
		\nu_{26} &= \mathfrak{d}^{3}\Big(\fix{(-2q^{-3}-4q^{-9})\epsilon_{1}} + (4q^{-6}+2q^{-12})\epsilon_{10} - 2q^{-9}\epsilon_{13} + 2q^{-6}\epsilon_{16} \\ 
		&  + \fix{(-q^{-3}-q^{-15})\epsilon_{17}} - 2q^{-9}\epsilon_{19} + (1+q^{-12})\epsilon_{26} + 2q^{-6}\epsilon_{28} \\ 
		&  + (2q^{-4}+4q^{-10})\epsilon_{36} + \fix{(-4q^{-5}-2q^{-11})\epsilon_{39}} + \fix{(-q^{-1}-4q^{-7}-q^{-13})\epsilon_{45}} \\
		&+ (q^{-2}+4q^{-8}+q^{-14})\epsilon_{54}\Big). \\
		\nu_{28} &= \mathfrak{d}^{3}\Big(\fix{(-2q^{-3}-4q^{-9})\epsilon_{1}} + (4q^{-6}+2q^{-12})\epsilon_{10} - 2q^{-9}\epsilon_{13} + 2q^{-6}\epsilon_{16} \\ 
		&  - 2q^{-9}\epsilon_{17} + \fix{(-q^{-3}-q^{-15})\epsilon_{19}} + 2q^{-6}\epsilon_{26} + (1+q^{-12})\epsilon_{28} \\
		&  + (2q^{-4}+4q^{-10})\epsilon_{36} + \fix{(-4q^{-5}-2q^{-11})\epsilon_{39}} + \fix{(-q^{-1}-4q^{-7}-q^{-13})\epsilon_{45}} \\
		&+ (q^{-2}+4q^{-8}+q^{-14})\epsilon_{54}\Big). \\
		\nu_{36} &= \mathfrak{d}^{3}\Big(\fix{(-7q^{-5}-2q^{-11})\epsilon_{1}} + (2q^{-2}+7q^{-8})\epsilon_{10} + \fix{(-2q^{-5}-q^{-11})\epsilon_{13}} \\
		&+ (q^{-2}+2q^{-8})\epsilon_{16}  + \fix{(-2q^{-5}-q^{-11})\epsilon_{17}} + \fix{(-2q^{-5}-q^{-11})\epsilon_{19}} + (q^{-2}+2q^{-8})\epsilon_{26}  \\ 
		& + (q^{-2}+2q^{-8})\epsilon_{28} + (1+6q^{-6}+2q^{-12})\epsilon_{36} + \fix{(-2q^{-1}-6q^{-7}-q^{-13})\epsilon_{39}}\\
		& + \fix{(-4q^{-3}-5q^{-9})\epsilon_{45}} + (5q^{-4}+4q^{-10})\epsilon_{54}\Big). \\
		\nu_{39} &= \mathfrak{d}^{3}\Big((5q^{-4}+q^{-10})\epsilon_{1} + \fix{(-q^{-1}-5q^{-7})\epsilon_{10}} + (q^{-4}+q^{-10})\epsilon_{13} \\ 
		&   + \fix{(-q^{-1}-q^{-7})\epsilon_{16}} + (q^{-4}+q^{-10})\epsilon_{17} + (q^{-4}+q^{-10})\epsilon_{19} + \fix{(-q^{-1}-q^{-7})\epsilon_{26}}  \\ 
		& + \fix{(-q^{-1}-q^{-7})\epsilon_{28}} + \fix{(-5q^{-5}-q^{-11})\epsilon_{36}} + (1+5q^{-6})\epsilon_{39} + (3q^{-2}+3q^{-8})\epsilon_{45}\\
		& + \fix{(-3q^{-3}-3q^{-9})\epsilon_{54}}\Big). \\
		\nu_{45} &= \mathfrak{d}^{3}\Big((2q^{-2}+7q^{-8})\epsilon_{1} + \fix{(-7q^{-5}-2q^{-11})\epsilon_{10}} + (q^{-2}+2q^{-8})\epsilon_{13}  \\ 
		& + \fix{(-2q^{-5}-q^{-11})\epsilon_{16}} + (q^{-2}+2q^{-8})\epsilon_{17} + (q^{-2}+2q^{-8})\epsilon_{19} + \fix{(-2q^{-5}-q^{-11})\epsilon_{26}}  \\ 
		& + \fix{(-2q^{-5}-q^{-11})\epsilon_{28}} + \fix{(-4q^{-3}-5q^{-9})\epsilon_{36}} + (5q^{-4}+4q^{-10})\epsilon_{39} \\
		&+ (1+6q^{-6}+2q^{-12})\epsilon_{45} + \fix{(-2q^{-1}-6q^{-7}-q^{-13})\epsilon_{54}}\Big). \\
		\nu_{54} &= \mathfrak{d}^{3}\Big(\fix{(-q^{-1}-5q^{-7})\epsilon_{1}} + (5q^{-4}+q^{-10})\epsilon_{10} + \fix{(-q^{-1}-q^{-7})\epsilon_{13}}  \\ 
		& + (q^{-4}+q^{-10})\epsilon_{16} + \fix{(-q^{-1}-q^{-7})\epsilon_{17}} + \fix{(-q^{-1}-q^{-7})\epsilon_{19}} \\ & + (q^{-4}+q^{-10})\epsilon_{26} + (q^{-4}+q^{-10})\epsilon_{28}  + (3q^{-2}+3q^{-8})\epsilon_{36} + \fix{(-3q^{-3}-3q^{-9})\epsilon_{39}} \\
		&+ \fix{(-5q^{-5}-q^{-11})\epsilon_{45}} + (1+5q^{-6})\epsilon_{54}\Big).
	\end{align*}
}

\subsubsection{The blocks of size  6}
We invert only one of the relations, as the other are obtained by renaming the variables.
{\small\begin{align*}
		\nu_{2}  =& \d^2\big(\epsilon_{2} + q^{-6}\epsilon_{6} + q^{-3}\epsilon_{29} + q^{-3}\epsilon_{31} - q^{-2}\epsilon_{42} - q^{-4}\epsilon_{48}\big) \\
		\nu_{6}  =& \d^2\big(q^{-6}\epsilon_{2} + \epsilon_{6} + q^{-3}\epsilon_{29} + q^{-3}\epsilon_{31} - q^{-2}\epsilon_{42} - q^{-4}\epsilon_{48}\big) \\
		\nu_{29} =& \d^2\big(q^{-3}\epsilon_{2} + q^{-3}\epsilon_{6} + \epsilon_{29} + q^{-6}\epsilon_{31} - q^{-5}\epsilon_{42} - q^{-1}\epsilon_{48}\big) \\
		\nu_{31} =& \d^2\big(q^{-3}\epsilon_{2} + q^{-3}\epsilon_{6} + q^{-6}\epsilon_{29} + \epsilon_{31} - q^{-5}\epsilon_{42} - q^{-1}\epsilon_{48}\big) \\
		\nu_{42} =& \mathfrak{d}^{2}\Big(-2q^{-4}\epsilon_{2} - 2q^{-4}\epsilon_{6} + \fix{(-q^{-1}-q^{-7})\epsilon_{29}} + \fix{(-q^{-1}-q^{-7})\epsilon_{31}} \\ &  + (1+q^{-6})\epsilon_{42} + (q^{-2}+q^{-8})\epsilon_{48}\Big). \\
		\nu_{48} =& \mathfrak{d}^{2}\Big(\fix{(-q^{-2}-q^{-8})\epsilon_{2}} + \fix{(-q^{-2}-q^{-8})\epsilon_{6}} - 2q^{-5}\epsilon_{29} - 2q^{-5}\epsilon_{31} \\ &  + (q^{-4}+q^{-10})\epsilon_{42} + (1+q^{-6})\epsilon_{48}\Big)
	\end{align*}
}
\subsubsection{The blocks of size  2}
Again, we consider a single block as an example:
\begin{align*}
	\nu_{3}&=\d(\epsilon_{3} - q^{-3}\epsilon_{8}), & \nu_{8}&=\d(-q^{-3}\epsilon_{3} + \epsilon_{8}).
\end{align*}

\subsection{A braided equivalence}\label{sec:braided}

The formulas above lead to the following.
\begin{lemma}\label{lem:toptobot}
	The correspondence ``top$\,\mapsto$bottom'' is given by the  permutation
	\begin{align*}
		\texttt{p}=&
		(2,9)(3,5)(4,7)(6,11)(8,12)(14,15)(18,25)(20,27)(21,23)(22,31)\\
		&(24,29)(30,32)(33,42)(34,56)(35,40)(36,54)(37,44)(38,52)(39,45)\\
		&(41,49)(43,47)(46,53)(48,51)(50,55).
	\end{align*}
	Observe that the permutation is between modules of the same type. Moreover,  it preserves the fusion rules in $\Rep\Dd$.
\end{lemma}
\begin{proof}
	The definition of \texttt{p} is obtained in \com{socle.gi}, by observation of the character formulas in Section \ref{sec:chars}.
	To check the compatibility, we use \com{braided.gi}, based on Lemma \ref{lem:p-fusion-compat}.
\end{proof}

\begin{proposition}\label{prop:p-braided-equivalence}
	The permutation $\texttt{p} \in \mathbb{S}_{56}$ of the irreducible $\Dd$-modules is induced by a braided tensor autoequivalence $F: \Rep\Dd\xrightarrow{\sim} \Rep\Dd$.
	That is, $F(M_k) \cong M_{\texttt{p}(k)}$ for all $k \in \{1, \dots, 56\}$. 
\end{proposition}

\begin{proof}
	Set $\mathcal{R}=\Rep\Dd$.	We will construct a concrete functor $F \in \Autbr(\mathcal{R})$ whose permutation action on $\Irr(\mathcal{R})$ matches $\texttt{p}$ identically on all 56 simple objects.
	We consider the equivalence $\mathcal{R}\simeq \mathcal{R}_1\boxtimes\mathcal{R}_2$, for $\mathcal{R}_1=\Rep \Do(\Alt_4)$ and $\mathcal{R}_2= \Rep \Do(C_2)$, cf. \S\ref{sec:direct}.
	Observe that this is a braided equivalence, since $\Dd\simeq\Dd_1\otimes \Dd_2$ is an isomorphism of quasitriangular Hopf algebras. 
	Indeed, as 	$\delta_{(g_1,g_2)}=\delta_{g_1}\otimes\delta_{g_2}$ and $(g_1,g_2)=g_1\otimes g_2$, the
	$R$-matrix $R_\Dd=\sum_{g\in G}\delta_g\otimes g$ of $\Dd$ corresponds to $R_{\Dd_1}\otimes R_{\Dd_2}$, up to
	reordering the tensor factors. 
	
	Hence our strategy is as follows: we present two braided equivalences $F_i\colon \Rep \Dd_i\to \Rep\Dd_i$, $i=1,2$, and obtain $F$ as $F_1\boxtimes F_2$.
	\begin{itemize}[leftmargin=*]
		\item Let	$F_1\colon \mathcal{R}_1\to \mathcal{R}_1$ be the braided functor associated to the automorphism $\phi=\phi_{(12)}$ in $\Aut \Alt_4$ given by (outer) conjugation by $(12)\in\mathbb{S}_4$: i.e.
		\begin{align*}
			\phi(x)&=x^{-1}, & \phi(z)&=z, & \phi(y)&=yz.
		\end{align*}
		Namely, we let $F_1(P(g,\varrho))=P(\phi(g),\varrho\circ\phi^{-1})$ on the objects $P(g,\varrho)\in\mathcal{R}_1$. More precisely, we have
		\begin{align*}
			F_1(P(e,\tau_i))&=P(e,\tau_{-i}), &
			F_1(P(e,\tau_{\st}))&=P(e,\tau_{\st}), \\
			F_1(P(z,\chi_{(a,b)}))&=P(z,\chi_{(a,a+b)}), &
			F_1(P(x^i,\zeta^k))&=P(x^{j},\zeta^{k}), i\neq j.
		\end{align*}
		
		\item Let \(F_2\colon \mathcal{R}_2\to\mathcal{R}_2\) be the braided autoequivalence given by $N(i,\sigma_j)\mapsto N(j,\sigma_i)$: this is the electric–magnetic duality of the toric code in \cite{FS15}.
	\end{itemize}
	
	If we let $F=F_1\boxtimes F_2$, we obtain a braided functor such that
	\begin{align*}
		F(M(s,\tau_{ij}))&\simeq M(i,\tau_{s,\,-j}), &
		F(M(s,\rho_i))&\simeq M(i,\rho_s),\\
		F(M(s,\chi_{(i,j,k)}))&\simeq M(k,\chi_{(i,\,i+j,\,s)}), &
		F(M(s,\eta^h_\ell))&\simeq M(\ell,\eta^{3-h}_{3s+2\ell}),
	\end{align*}
	where the first argument of $M$ is read modulo $2$.	A case-by-case verification shows that the permutation induced by $F$ on $\Lambda$ is precisely $\texttt{p}$.
\end{proof}

\end{document}